\documentclass[11pt,a4paper,reqno]{amsart}
\usepackage[margin=28mm]{geometry}
\usepackage{amssymb,mathtools,mathrsfs,microtype}
\usepackage[T1]{fontenc}
\usepackage{lmodern}
\usepackage{xcolor}
\usepackage[colorlinks=true,linkcolor=black,citecolor=black,urlcolor=black]{hyperref}
\hypersetup
{pdftitle={Riesz capacitary measures and the Minkowski problem},pdfauthor={Jinrong Hu, Yong Huang, Sinan Wang, Lu Zhang}}
\numberwithin{equation}{section}
\makeatletter
\renewcommand{\@defaultbiblabelstyle}[1]{[#1]}
\makeatother
\newtheorem{theorem}{Theorem}[section]
\newtheorem{proposition}[theorem]{Proposition}
\newtheorem{lemma}[theorem]{Lemma}

\theoremstyle{definition}
\newtheorem{definition}[theorem]{Definition}
\theoremstyle{remark}
\newtheorem{remark}[theorem]{Remark}
\newcommand{\R}{\mathbb R}
\newcommand{\Sphere}{\mathbb{S}^{n-1}}
\newcommand{\Capa}{\mathcal C_s}
\newcommand{\Energy}{\mathcal I_s}
\newcommand{\Prob}{\mathcal P}
\newcommand{\HH}{\mathcal H}

\newcommand{\Kn}{\mathcal K^n}
\newcommand{\Ko}{\mathcal K_o^n}
\newcommand{\Cp}{C^+(\Sphere)}
\newcommand{\CM}[2]{R_s(#1,#2)}

\newcommand{\balpha}{\boldsymbol{\alpha}}

\newcommand{\EE}{\mathcal E_s}
\newcommand{\ind}{\mathbf 1}

\DeclareMathOperator{\supp}{supp}

\DeclareMathOperator{\Lip}{Lip}
\DeclareMathOperator{\diam}{diam}

\DeclareMathOperator{\Int}{int}

\DeclareMathOperator*{\essinf}{ess\,inf}
\DeclareMathOperator{\dist}{dist}
\DeclareMathOperator{\BMO}{BMO}
\newcommand{\doi}[1]{\href{https://doi.org/#1}{\nolinkurl{#1}}}
\title[The Minkowski problem for Riesz capacity]{The Minkowski problem for Riesz capacity}
\author[J. Hu]{Jinrong Hu}
\address{Institut f\"{u}r Diskrete Mathematik und Geometrie, Technische Universit\"{a}t Wien, Wiedner Hauptstrasse 8-10, 1040 Wien, Austria}
\email{jinrong.hu@tuwien.ac.at}
\author[Y. Huang]{Yong Huang}
\address{School of Mathematics, Hunan University, Changsha, 410082, China}
\email{huangyong@hnu.edu.cn}
\author[S. Wang]{Sinan Wang}
\address{School of Mathematics, Hunan University, Changsha, 410082, China}
\email{wangsinan@hnu.edu.cn}
\author[L. Zhang]{Lu Zhang}
\address{School of Mathematics, Changsha University, Changsha, 410022, China}
\email{luzhang8790@163.com}
\date{}
\thanks{This work was supported by the National Natural Science Foundation of China (12231006) and the Austrian Science Fund (FWF):
10.55776/ESP1358925}

\begin{document}
\begin{abstract}

We establish the variational formula for the Riesz capacity associated with the kernel $|x-y|^{-(n-2s)}$ on arbitrary convex bodies in $\mathbb{R}^n$, where $n\geq 2$ and $0<s<1$. This formula defines the
Riesz capacitary measure and leads to the associated Minkowski problem. We establish existence and regularity results for $0<s<1$ and prove
uniqueness up to translation for $0<s\leq 1/2$.

\end{abstract}

\maketitle

\section{Introduction}\label{sec:intro}

The Minkowski problem, which concerns the reconstruction of a convex body from a prescribed geometric measure, is one of the fundamental problems in convex geometry. The classical Minkowski problem prescribing the surface area measure was introduced and solved by Minkowski \cite{M897,M903} in the discrete case, and was subsequently extended to general convex bodies by Aleksandrov \cite{A38,A39}. Building on Aleksandrov's foundational work, many further developments of the classical Minkowski problem have followed.  Over the past century, significant progress has been made in the study of
the existence, uniqueness, and regularity of solutions (see, e.g.,~\cite{Caffarelli1989reg,Caffarelli1990reg,Caffarelli1991reg,CY76,N53,P78}). The equality condition of the Brunn-Minkowski inequality characterizes the uniqueness of the solution, as explained in \cite{Schneider2014}. 
Since the surface area measure arises naturally from the first variation of volume under Minkowski addition, it is natural to investigate geometric measures associated with other geometric functionals and their corresponding Minkowski problems. This point of view has played an important role in the development of the Brunn--Minkowski theory and its extensions.

At the intersection of convex geometry, potential theory, and elliptic partial differential equations lies the Minkowski problem for capacity. In contrast to the surface area measure, a capacitary measure depends not only on the geometry of the boundary of a convex body but also on the boundary behavior of its electric potential. For Newtonian capacity, Jerison \cite{JerisonDirect1996,Jerison1996} developed a variational approach to the associated Minkowski problem and investigated the regularity of its solutions.  This work constitutes a fundamental contribution to potential theory and the regularity theory of fully nonlinear PDEs. It formulates
and comprehensively resolves an intriguing potential-theoretic problem for convex bodies, consolidating
a range of challenging and pivotal results from disparate areas of analysis, as well as demonstrating their
cohesive application. Uniqueness is associated with the related Brunn-Minkowski inequality, which was
given by Borell \cite{Borell1983}, while the equality case was characterized by Caffarelli, Jerison, and Lieb \cite{CJL1996}.  As a further extension, Colesanti, Nystr\"om, Salani, Xiao, Yang, and Zhang~\cite{CNSXYZ2015} established a Hadamard variational formula for the $q$-capacity associated with the $q$-th Laplace equation for $1<q<n$ and studied the corresponding Minkowski problem. Zou and Xiong~\cite{ZX2020} later extended these results
to the setting of $L_p$ Brunn--Minkowski theory. For further developments,
see~\cite{HYZ18, XX22, Xiong19}. Related Minkowski problems involving nonlinear capacity and the harmonic Green function were studied in~\cite{AGHLV2022,ALSV2021}.

We consider the corresponding Minkowski problem for the $2s$-Riesz capacity associated
with the fractional Laplacian $(-\Delta)^s$. Riesz capacity is closely related to Riesz energy, which arises in the study of nonlocal variational problems, such as those involving charged liquid drops (see \cite{GNR15}). Regarding the geometric properties of Riesz capacity, Novaga and Ruffini \cite{NR2015} established the Brunn--Minkowski inequality for the $1$-Riesz capacity, corresponding to the fractional Laplacian of order $s=1/2$. More recently, Zhang \cite{Zhang2025} established the Hadamard variational formula for Riesz capacity in the smooth setting and formulated the associated Minkowski problem. It would be interesting to extend the variational formula to arbitrary convex bodies and investigate the existence, uniqueness and regularity of solutions to this problem.

To describe the problem more precisely, let $n\geq2$, $0<s<1$, and let $E\subset\mathbb R^n$ be a nonempty compact set. The Riesz energy of order $2s$ is defined by
\begin{equation}\label{eq:capacity}
 \Energy(E)=\inf_{\lambda\in\Prob(E)}
 \iint_{E\times E}\frac{d\lambda(x)\,d\lambda(y)}{|x-y|^{n-2s}},
\end{equation}
where $\Prob(E)$ denotes the set of probability measures supported on $E$. The associated Riesz capacity is defined by (see \cite{Landkof1972})
\[
 \Capa(E)=\frac{1}{\Energy(E)}.
\]
For a compact set of positive capacity, the infimum in \eqref{eq:capacity} is attained by a unique equilibrium probability measure $\lambda_E$. The normalized capacitary potential is given by
\[
 U_E(x)=\Capa(E)\int_E\frac{d\lambda_E(y)}{|x-y|^{n-2s}}.
\]
In particular, when $E=K$ is a convex body, $U_K$ solves the following exterior Dirichlet problem for the fractional Laplacian (cf. \cite{GNR15,Landkof1972,NR2015}):
\begin{equation}\label{capequ*}
\left\{
\begin{array}{ll}
(-\Delta)^s U_K=0, & \text{in }\mathbb R^n\setminus K,\\
U_K=1, & \text{on }K,\\
\displaystyle\lim_{|x|\to\infty}U_K(x)=0.
\end{array}\right.
\end{equation}
For $0<s<1$, the relevant boundary quantity is a fractional boundary trace, whereas in the Newtonian case ($s=1$) it is the ordinary normal derivative.

The key to formulating the Minkowski problem for general Borel measures lies in establishing a variational formula for geometric functionals that is valid for arbitrary convex bodies.  For smooth convex bodies, the first variation of Riesz capacity is a boundary integral in which the normal displacement is weighted by the square of the fractional normal trace. For a general convex body, we begin by differentiating the Riesz energy under radial deformations (see Subsection \ref{sub:radial-energy}). This gives a radial variational measure without any smoothness assumption on the boundary. The difficulty is to identify its density. We must first show that the trace exists and is finite almost everywhere. Even when the traces converge almost everywhere under approximation, their squares could still concentrate on boundary patches of vanishing area. Tangent-ball estimates give a finite trace almost everywhere and a pointwise lower bound on each boundary patch. To bound the average of the squared trace on the same patch, we use the boundary Harnack principle to compare the trace with that of a truncated body that agrees with the original body near the boundary point. Together, these bounds yield a uniform Muckenhoupt \(A_1\) estimate (See Subsections \ref{sub:normal-traces}-\ref{sub:boundary-weights}) . The resulting higher integrability rules out concentration, so almost-everywhere convergence of the traces along outer parallel bodies allows us to pass to the limit in the boundary integral.
This identifies the density of the radial variational measure and shows that it gives no mass to points with more than one outer normal (see Subsection \ref{sub:radial-density}). At points with a unique outer normal, we can determine the first-order radial displacement induced by a perturbation of the support function. Applying the radial formula to this displacement yields the Hadamard variational formula of the Riesz capacity for arbitrary convex bodies.

More precisely, let $v_K=1-U_K$, and denote by $\nu_K(x)$ the outer unit normal of $K$ at a regular boundary point $x$. We show that the fractional normal derivative
\begin{equation}\label{eq:trace}
 q_K(x)=\lim_{t\to0^+}\frac{v_K(x+t\nu_K(x))}{t^s}
\end{equation}
exists for $\HH^{n-1}$-almost every $x\in\partial K$ in Lemma \ref{lem:tangent}. This leads to the following definition of Riesz capacitary measure.

\begin{definition}\label{def:capacitary-measure}
Let $n\geq2$, $0<s<1$, and let $K\subset\R^n$ be a convex body. For a Borel set $\eta\subset\Sphere$, the Riesz capacitary measure of $K$ is defined by
\begin{equation}\label{eq:boundary-measure}
 \CM{K}{\eta}=\gamma_{n,s}\int_{\nu_K^{-1}(\eta)}q_K(x)^2\,d\HH^{n-1}(x),
\end{equation}
where  $\gamma_{n,s}= \frac{\Gamma(1+s)^2\,\Gamma\!\left(\frac{n}{2}-s\right)}{2^{2s}\pi^{n/2}\Gamma(s)}$.
\end{definition}

Using the boundary representation of the radial variational measure, we establish the following Hadamard variational formula (see Theorem \ref{thm:wulff-variation}). For a convex body $K$ containing the origin in its interior and $f\in C(\Sphere)$, let $K_t=[h_K+tf]$ be the Wulff shape associated with $h_K+tf$. Then
\[
 \left.\frac{d}{dt}\Capa(K_t)\right|_{t=0}
 =\int_{\Sphere}f(\xi)\,d\CM{K}{\xi}.
\]
 In addition, we establish weak continuity of the Riesz capacitary measure under Hausdorff convergence of convex bodies (see Proposition \ref{eq:weak-continuity}). These results pave the way for solving the following problem.

\noindent\textbf{The Minkowski problem for Riesz capacity.}
Given a nonzero finite positive Borel measure $\mu$ on $\Sphere$, what are the necessary and sufficient conditions on $\mu$ so that there exists a convex body $K$ such that
\begin{equation}\label{eq:weak-equation}
 \CM{K}{\cdot}=\mu.
\end{equation}

To solve this problem, we work within a variational framework. Set 
\begin{equation}\label{eq:extremal-definition}
 H_\mu(E) = \int_{\Sphere} h_E\,d\mu, \qquad
 S_\mu = \sup\{\Capa(E) : E \in \Kn,\ H_\mu(E) = 1\}.
\end{equation}
Following Jerison’s method \cite{JerisonDirect1996,Jerison1996}, we maximize $\Capa(E)$ subject to $ H_\mu(E)=1$. A difficulty in this approach is that, when $1/2<s<1$, a compact convex set with empty interior may have positive Riesz capacity. Consequently, positivity of the capacity of a maximizer does not ensure that it is a convex body. By considering a thickening of a lower-dimensional maximizer and a suitable trial equilibrium measure, we obtain a gain in capacity of order at least $\varepsilon^{2s-1}$ in the positive-capacity degenerate case, whereas the cost of restoring the constraint is of order $\varepsilon$. Since $s<1$, this excludes degeneration. Combining this argument with the variational formula, we obtain the existence result throughout the range $0<s<1$.  The critical case $n-2s=1$ requires an additional normalization, since the Riesz capacitary measure is invariant under dilations.

The first main result is as follows.

\begin{theorem}\label{thm:existence}
Let $n\ge2$, $0<s<1$, and let $\mu$ be a nonzero finite
positive Borel measure on $\Sphere$. If $n-2s\ne1$, there exists a convex body $K\subset\R^n$
satisfying
\[
 \CM{K}{\cdot}=\mu
\]
if and only if 
the following conditions hold:
\begin{enumerate}
\renewcommand{\labelenumi}{(\roman{enumi})}

\item The measure $\mu$ is not concentrated on any great
subsphere; equivalently,
\begin{equation}\label{not concentrated on any great}
 \int_{\Sphere}|\theta\cdot\xi|\,d\mu(\xi)>0
 \qquad\text{for every }\theta\in\Sphere.
\end{equation}

\item The centroid of $\mu$ is at the origin; equivalently,
\begin{equation}\label{eq:admissibility}
 \int_{\Sphere}\xi\,d\mu(\xi)=0.
\end{equation}

\end{enumerate}
If $n-2s=1$, equivalently $n=2$ and $s=1/2$, such a convex
body exists if and only if conditions \textup{(i)}
and \textup{(ii)} hold and $S_\mu=1$, where $S_\mu$ is
defined in \eqref{eq:extremal-definition}.
\end{theorem}

For $0<s\le1/2$, Clark and Laugesen
\cite[Theorems~2 and~4]{ClarkLaugesen2026BM} proved that
$F_s=\mathcal C_s^{1/(n-2s)}$ satisfies
\[
F_s((1-t)K+tL)\ge(1-t)F_s(K)+tF_s(L),\qquad 0\le t\le1,
\]
with equality for $0<t<1$  when $K$ and $L$ are homothetic. Combining this inequality with the first variation formula yields the
following uniqueness result.

\begin{theorem}\label{thm:intro-rev-uniqueness}
Let $n\ge2$, $0<s\le1/2$, and let $K,L$ be convex bodies such that
$R_s(K,\cdot)=R_s(L,\cdot)$. Then
\[
\begin{cases}
L=K+z\quad\text{for some }z\in\mathbb R^n,& n-2s>1,\\
L=rK+z\quad\text{for some }r>0,\ z\in\mathbb R^2,& n-2s=1.
\end{cases}
\]
\end{theorem}

The uniqueness statement is restricted to $0<s\le1/2$.
The corresponding global Brunn--Minkowski inequality for $1/2<s<1$
remains open, as stated in \cite{ClarkLaugesen2026BM}.

In addition to existence and uniqueness, we investigate the regularity of weak solutions to the Riesz capacitary Minkowski problem. In the smooth setting, the solvability of the Riesz capacitary Minkowski problem is equivalent to solving the following Monge--Amp\`ere equation
\[
\det(\nabla^2 h+h I) 
 =\frac{f(\xi)}{ \gamma_{n,s}q_{[h]}(\nabla h(\xi)+h(\xi)\xi)^2},
 \qquad {\rm for}\ \xi\in\Sphere,
\]
where $\nabla$ and $\nabla^2$ denote the spherical gradient and Hessian, respectively. Due to the presence of the nonlocal boundary trace on the right-hand side, the regularity theory for the classical Minkowski problem cannot be applied directly. In particular, regularity of the trace itself depends on the regularity of the unknown boundary. To overcome this difficulty, we employ a weighted section method inspired by Jerison \cite{Jerison1996}. By establishing a weighted estimate on convex caps using supporting half-space comparisons and boundary square estimates, we obtain the localization condition for the associated Monge--Amp\`ere equation in projective coordinates. This yields strict convexity and $C^{1,\beta}$ regularity for some $\beta>0$. Combining boundary quotient estimates for the fractional Laplacian (cf. \cite{AR2020reg,RS2017reg}) with the interior regularity theory for the Monge--Amp\`ere equation (cf. \cite{Caffarelli1989reg,Caffarelli1990reg,Caffarelli1991reg}), we further obtain the following regularity result.

\begin{theorem}\label{thm:intro-regularity}
Let $n\geq2$, $0<s<1$, and let $K\subset\R^n$ be a convex body satisfying
\[
 d\CM{K}{\xi}=f(\xi)\,d\sigma(\xi),
\]
where $f$ is measurable and $0<f_-\leq f\leq f_+<\infty$ almost everywhere on $\Sphere$. Then $K$ is strictly convex and $\partial K\in C^{1,\beta}$ for some $\beta\in(0,1)$.  If, in addition, \(f\in C^{k,\alpha}(\Sphere)\) for some integer
\(k\geq 0\) and some \(\alpha\in(0,1)\), then \(\partial K\) is of
class \(C^{k+2,\alpha}\).

\end{theorem}

The paper is organized as follows. Section~\ref{sec:prelim} reviews basic
facts about convex bodies, Riesz capacity, and potential theory. In Section~\ref{sec:boundary}, we study radial variations and derive the boundary representation of the associated variational measure. We then establish variational formulas for Riesz capacity in Section~\ref{sec:variational-main} and investigate the existence and
uniqueness of solutions to the Riesz capacitary Minkowski problem in Section~\ref{sec:ex}. Finally, Section~\ref{sec:reg} establishes the regularity of solutions.

\section{Preliminaries}\label{sec:prelim}

We recall some basic facts about convex bodies, Riesz capacity, and potential theory.

\subsection{Convex bodies}\label{sub:geometry}

For the theory of convex bodies, we refer to Schneider's book \cite{Schneider2014}.  We work in the Euclidean space $\mathbb{R}^n$. For
$x,y\in\mathbb{R}^n$, we write $x\cdot y$ for their Euclidean inner product and $|x|=(x\cdot x)^{1/2}$ for the corresponding norm. For $x\ne0$, set $\bar x=x/|x|$.    $B_r(z)$ denotes the Euclidean ball of radius $r$ centered at $z$, and $V$ denotes $n$-dimensional volume. Set $B_r:=B_r(o)$ and $B:=B_1$. The unit sphere is written by $\Sphere$.  Let $\omega_n$ denote the volume of $B$. Denote by $C(\Sphere)$ the set of continuous functions in $\Sphere$, by $\Cp$ the set of strictly positive functions in $C(\Sphere)$.  For $f \in C(\Sphere)$, define the norm
$\|f\|_\infty=\max_{u\in\Sphere}|f(u)|$. We denote by $\Kn$ the set of convex bodies in $\mathbb{R}^n$ and by $\Ko$ the subset consisting of those containing the origin in their interiors.

For $K\in\Kn$, given $x\in \Sphere$, the support function is defined by
\[
 h_K(x)=\max_{y\in K}x\cdot y.
\]
For $K\in\Ko$, the radial function
$\varrho_K:\Sphere\to(0,\infty)$ is defined by
\[
 \varrho_K(u)=\max\{a\ge0:au\in K\}.
\]
The corresponding radial map is
\[
 r_K:\Sphere\longrightarrow\partial K,
 \qquad r_K(u)=\varrho_K(u)u.
\]
Since the origin lies in the interior of $K$, each ray
$\{au:a\ge0\}$, with $u\in\Sphere$, meets $\partial K$
at exactly one point. Thus $r_K$ is a bijection, with inverse
\[
 r_K^{-1}:\partial K\longrightarrow\Sphere,
 \qquad r_K^{-1}(x)=\frac{x}{|x|}.
\]
The radial map is a bi-Lipschitz homeomorphism onto $\partial K$. The support and radial functions satisfy
\begin{equation}\label{eq:support-radial}
 h_K(v)=\max_{u\in\Sphere}(u\cdot v)\varrho_K(u),
 \qquad
 \varrho_K(u)^{-1}=\max_{v\in\Sphere}\frac{u\cdot v}{h_K(v)}.
\end{equation}
Uniform convergence of either function, with the limit in $\Ko$, is equivalent to Hausdorff convergence. 

For $K,L\in\Kn$, their Minkowski sum (addition) is defined by
\[
 K+L=\{x+y:x\in K,\ y\in L\}.
\]
The Hausdorff distance between $K,L\in\Kn$ is defined by
\[
 d_H(K,L)
 =\max_{u\in\Sphere}|h_K(u)-h_L(u)|
 =\|h_K-h_L\|_\infty.
\]
 Hausdorff convergence of compact convex sets is equivalent
to uniform convergence of their support functions on $\Sphere$.

For a compact convex subset $K$ in $\mathbb{R}^n$ and $v \in \Sphere$, the supporting hyperplane $H_{K}(v)$ of $K$ at $v$ is given by
\[
 H_K(v)=\{x \in \mathbb{R}^n:x\cdot v=h_K(v)\}.
\]
For $x \in H_K(v)$, we say $v$ is an outer unit normal of $K$ at $x\in \partial K$.

 Given a convex body $K$ in $\mathbb{R}^n$, for $\mathcal{H}^{n-1}$ almost all $X\in \partial K$, the unit outer normal of $K$ at $X$ is unique. In such case, denote by $\nu_{K}$ the Gauss map that takes $X\in \partial K$ to its unique unit outer normal.
  For $\omega\subset \Sphere$, the inverse Gauss map $\nu^{-1}_{K}$ is expressed as
\begin{equation*}
\nu^{-1}_{K}(\omega)=\{X\in \partial K:  \nu_{K}(X) {\rm \ is \ defined \ and }\ \nu_{K}(X)\in \omega\}.
\end{equation*}
For those $u$ such that $\nu_K$ is well-defined at $\varrho_K(u)u\in \partial K$, we write $\alpha_K(u)$ for $\nu_{K}(\varrho_K(u)u)$. 

Let $\eta \subset \Sphere$ be a Borel set. The reverse radial Gauss image of $K$, denoted by $\alpha^{*}_{K}(\eta)$, is defined to be the set of all radial directions such that the corresponding boundary points have at least one outer unit normal in $\eta$, i.e.,
\[
\alpha^{*}_K(\eta)=\{u\in \Sphere: \varrho_{K}(u)u\cdot v=h_{K}(v) \ {\rm for \ some} \ v \in  \eta \}.
\]

Let $\sigma_K$ be the set of points $x \in \partial K$ at which
the outer unit normal is not unique.

Write the normal cone as
\[
 N_K(x)=\{u:u\cdot(y-x)\le0\text{ for every }y\in K\}.
\]

For $h\in\Cp$, the Wulff shape $[h]$ generated by $h$ is the convex body defined by 
\begin{equation}\label{eq:wulff}
 [h]=\{x\in\R^n:x\cdot v\le h(v)\text{ for all }v\in\Sphere\}.
\end{equation}
It is clear that $h_{[h]}\le h$, and
\begin{equation}\label{eq:wulff-gauge}
 \varrho_{[h]}(u)^{-1}
   =\max_{v\in\Sphere}\frac{u\cdot v}{h(v)}.
\end{equation}

\subsection{Riesz capacity and equilibrium potential}\label{sub:potentials}
Here and throughout the paper, ``quasi-everywhere'' means
outside a set of zero Riesz capacity. For functions with finite difference energy, put
\[
\EE(u,v)=\iint_{\R^n\times\R^n}\frac{(u(x)-u(y))(v(x)-v(y))}{|x-y|^{n+2s}}\,dx\,dy,
 \qquad [u]_s^2=\EE(u,u).
\]
The fractional Sobolev notation is consistent with \cite{DNPV2012}. The homogeneous space $\dot H^s(\R^n)$ is the completion of $C_c^\infty$ in this seminorm, represented in $L^{2n/(n-2s)}$. We use quasi-continuous representatives. For a positive measure $\lambda$, write $\Energy(\lambda)=\iint_{\R^n\times\R^n}\frac{d\lambda(x)\,d\lambda(y)}{|x-y|^{n-2s}}$. The equilibrium probability measure $\lambda_E$ of a compact set of positive capacity is unique. The equivalent Dirichlet formulation is
\begin{equation}\label{eq:dirichlet}
 \Capa(E)=a_{n,s}\min\left\{[u]_s^2:u\in\dot H^s,
       \ u\geq1\text{ quasi-everywhere on }E\right\},
\end{equation}
where $a_{n,s}>0$, and $[u]_s$ denotes the fractional Sobolev seminorm of $u$ for $0<s<1$,
defined by (see, e.g., \cite{Landkof1972})
\[
 [u]_s
 =\left(
 \iint_{\R^n\times\R^n}
 \frac{|u(x)-u(y)|^2}{|x-y|^{n+2s}}\,dx\,dy
 \right)^{1/2}.
\]

The minimizer $U_E$ satisfies $0\leq U_E\leq1$, is equal to $1$ quasi-everywhere on $E$, and satisfies
\begin{equation}\label{eq:euler}
 \EE(U_E,\zeta)=0
 \quad\text{if }\zeta\in\dot H^s,
 \quad\zeta=0\text{ quasi-everywhere on }E.
\end{equation}
Indeed, $U_E+t\zeta$ is admissible for both positive and negative
values of $t$. The equilibrium potential admits the representation
\[
 U_E(x)=\Capa(E)\int_E\frac{d\lambda_E(y)}{|x-y|^{n-2s}}
 \quad\text{quasi-everywhere in }\mathbb R^n.
\]
On $\mathbb R^n\setminus E$, we define $U_E$ pointwise
by the integral above. With this choice,
$U_E\in C^\infty(\mathbb R^n\setminus E)$. Its normalization follows from the equilibrium value $\Energy(E)$ of the unnormalized potential on $E$, outside a set of zero capacity.

 We write $v_E=1-U_E$. The following monotonicity property of capacitary potentials will be used.
\begin{lemma}\label{lem:potential-comparison}
Let $L\subset K\subset\R^n$ be compact sets of positive capacity.
Then
\[
 U_L\le U_K
 \quad\text{quasi-everywhere in }\R^n.
\]
Equivalently, $v_K\le v_L$ quasi-everywhere in $\R^n$.
\end{lemma}

\begin{proof}
Set \(u=U_L-U_K\) and \(w=u_+=\max\{u,0\}\). Since the positive-part map is
\(1\)-Lipschitz and fixes zero, \(w\in\dot H^s(\R^n)\). Moreover,
\(U_L\le 1\) quasi-everywhere in \(\R^n\) and \(U_K=1\)
quasi-everywhere on \(K\). Hence \(w=0\) quasi-everywhere on \(K\)
and thus also on \(L\).

For each \(E\in\{L,K\}\), the function \(U_E+t w\) is admissible
for every \(t\in\R\). Differentiating its energy at \(t=0\) and
using the minimality of \(U_E\), we obtain \(\EE(U_E,w)=0\).
Subtracting the two identities gives \(\EE(u,w)=0\).

Due to
\[
  (a-b)(a_+-b_+)\ge |a_+-b_+|^2,
\ {\rm  for} \  a,b\in\R,
\]
this yields \(\EE(w,w)\le\EE(u,w)=0\). Thus \(w\) is the
zero element of \(\dot H^s(\R^n)\), and its quasi-continuous
representative vanishes quasi-everywhere. It follows that
\(U_L\le U_K\) quasi-everywhere in \(\R^n\). The assertion for
\(v_K\) and \(v_L\) follows from \(v_E=1-U_E\).
\end{proof}

Define
\begin{equation}\label{eq:fourier-normalization}
 \widetilde{\mathcal C}_s(K)=\kappa_{n,s}\Capa(K),
 \qquad
 \kappa_{n,s}=\frac{4^s\pi^{n/2}\Gamma(s)}{\Gamma(n/2-s)}
 \qquad \  {\rm for} \ 0<s<1.
\end{equation}
Use the unitary convention
$\widehat\lambda(\xi)=(2\pi)^{-n/2}
\int_{\R^n} e^{-ix\cdot\xi}\,d\lambda(x)$.
The Fourier representation of Riesz energy gives
\begin{equation}\label{eq:fourier-capacity-endpoints}
 \widetilde{\mathcal C}_s(K)
 =
 \left[
  \inf_{\lambda\in\Prob(K)}
  \int_{\R^n}\frac{|\widehat\lambda(\xi)|^2}{|\xi|^{2s}}\,d\xi
 \right]^{-1}.
\end{equation}
Indeed, the integral for a fixed $\lambda$ equals
$\Energy(\lambda)/\kappa_{n,s}$; see \cite{Landkof1972}.
Thus this normalization is determined by the Fourier multiplier,
and the corresponding variational measure is
$\widetilde R_s(K,\cdot)=\kappa_{n,s}\CM{K}{\cdot}$.

At $s=0$, the Fourier energy is finite precisely when
$d\lambda=\rho\,dx$ with $\rho\in L^2(\R^n)$, and Plancherel's
identity identifies it with $\int_{\R^n}\rho^2\,dx$. Consequently, for a
convex body $K$,
\begin{equation}\label{eq:zero-order-capacity}
 \widetilde{\mathcal C}_0(K)
 =
 \left[
  \inf_{\substack{\rho\in L^2(K),\ \rho\ge0\\
                   \int_K\rho\,dx=1}}
  \int_K\rho^2\,dx
 \right]^{-1}
 =V(K).
\end{equation}
In our normalization,  due to  $\kappa_{n,s}\sim n\omega_n/(2s)$, \cite[Corollary 1.2]{CL2025} reads
\begin{equation}\label{eq:volume-endpoint-limit}
 \lim_{s\rightarrow 0}\frac{n\omega_n}{2s}\Capa(K)=V(K),
 \qquad
 \lim_{s\rightarrow 0}\widetilde{\mathcal C}_s(K)=V(K).
\end{equation}

At $s=1$ and $n\ge3$, the Fourier formulation gives classical
Newtonian capacity in the Dirichlet normalization:
\begin{equation}\label{eq:newtonian-endpoint}
 \begin{aligned}
 \widetilde{\mathcal C}_1(K)
 &=(n-2)n\omega_n\,\mathcal C_1(K)\\
 &=\inf\left\{
    \int_{\R^n}|\nabla u|^2\,dx:
    u\in C_c^\infty(\R^n),\
     u\ge1\text{ in a neighborhood of }K
   \right\}.
 \end{aligned}
\end{equation}
Here $\mathcal C_1$ denotes the reciprocal minimum energy for the
Newtonian kernel $1/|x-y|^{n-2}$.
The equilibrium potential $U_{1,K}$ is harmonic in the exterior,
equals one on the conductor, and tends to zero at infinity.
The factor in \eqref{eq:newtonian-endpoint} agrees with the
fundamental solution
$1/((n-2)n\omega_n|x|^{n-2})$; see \cite{Jerison1996,Landkof1972}.
In the case $n=2$, this endpoint requires the separate theory of
logarithmic capacity.

The first variation measures at $s=0$ and $s=1$ are
\begin{equation}\label{eq:classical-endpoint-measures}
 \begin{aligned}
 \widetilde R_0(K,\eta)&=S(K,\eta),\\
 \widetilde R_1(K,\eta)
 &=\int_{\nu_K^{-1}(\eta)}
       |\partial_{\nu_K}U_{1,K}|^2\,d\HH^{n-1}
       \qquad {\rm for} \ n\ge3,
 \end{aligned}
\end{equation}
where $S(K,\cdot)$ is the surface area measure of $K$. The first identity follows from Aleksandrov's variational formula for volume. The second follows from the variational formula for Newtonian capacity, as proved in \cite{Jerison1996}.

For a fixed convex body $K$, every boundary point is regular for its exterior capacitary problem. Fix an interior ball. Convexity implies that $K\cap B_r(z)$ contains a ball of radius $c_Kr$ for every $z\in\partial K$ and sufficiently small $r$. The associated relative fractional capacity is bounded below by a constant times $r^{n-2s}$. The Wiener criterion of \cite[Theorem 1.1]{Bjorn2024}, which applies also to unbounded domains, therefore gives a continuous representative with $U_K=1$ on $K$.

We consider the class
\begin{equation}\label{eq:class}
 \kappa B\subset K\subset B,\qquad {\rm for}\ 0<\kappa<1.
\end{equation}
 At $z\in\partial K$, choose the radial direction $e=z/|z|$. If $y\in\partial K$ is sufficiently close to $z$ and $u$ is a supporting unit normal at $y$, then
\[
 u\cdot z=u\cdot y+u\cdot(z-y)\ge\kappa-|z-y|.
\]
Thus $u\cdot e\ge\kappa/2$ when $|z-y|<\kappa/2$. The convex graph representation in direction $e$ therefore has a uniformly bounded slope; the interior cone supplied by $\kappa B$ gives a common graph radius. In particular, there are $r_{*}>0$ and $c,C>0$, depending only on $n,\kappa$, such that
\begin{equation}\label{eq:uniform-area}
 c\ell^{n-1}\le \mathcal{H}^{n-1}(\partial K\cap B_\ell(z))
 \le C\ell^{n-1}\qquad {\rm for} \ 0<\ell<r_{*}.
\end{equation}
The lower estimate follows by projecting a graph disk onto its base; the upper estimate follows from its bounded area Jacobian. 

 For fixed $c_*,C_*>0$ and sufficiently small $\ell$, points of the exterior lying within $C_*\ell$ of $z$ and at distance at least $c_*\ell$ from $K$ admit Harnack chains with uniform parameters. Indeed, in an exterior epigraph chart, lift both points to a common height larger than the graph by a fixed multiple of $\ell$, join horizontally, and descend. The resulting path stays at distance at least $c\ell$ from the boundary and has length at most $C\ell$. A fixed number of overlapping balls of radius $c\ell/4$ covers it.

We now compare the potentials of two convex bodies $K$ and $L$ satisfying
\[
 K\cap B_{4\ell}(z)=L\cap B_{4\ell}(z),\qquad z\in\partial K.
\]
If $B_{\ell/2}(z_{*})\subset B_{2\ell}(z)\setminus K$, the boundary
Harnack principle of Ros-Oton and Serra \cite{RS2019BHP} (see also \cite{Bogdan1997})
gives
\begin{equation}\label{eq:local-bhp}
 \frac{v_K(y)}{v_L(y)}
 \le C(n,s)\frac{v_K(z_{*})}{v_L(z_{*})},
 \qquad  y\in B_{2\ell}(z)\setminus K.
\end{equation}

\section{Capacitary Riesz measures}\label{sec:boundary}

In this section, we fix $n\ge2$ and $0<s<1$.

\subsection{Radial variations}\label{sub:radial-energy}

\begin{lemma}\label{lem:kernel}
Let $E\subset\R^n$ be a compact
set of positive capacity, let $X\in C_c^1(\R^n;\R^n)$,
and set $F_t=\operatorname{Id}+tX$.
Then $t\mapsto\Capa(F_tE)$ is differentiable at $t=0$, and
\begin{equation}\label{eq:kernel-variation}
 D\Capa(E)[X]
 =(n-2s)\Capa(E)^2
 \iint_{E\times E}
 \frac{(X(x)-X(y))\cdot(x-y)}
 {|x-y|^{n-2s+2}}
 \,d\lambda_E(x)\,d\lambda_E(y),
\end{equation}
where $\lambda_E$ is the equilibrium probability measure of $E$.
\end{lemma}
\begin{proof}
Set \(p=n-2s\) and \(L=\Lip(X)\). For \(|t|L<1/2\), given $x,y\in \mathbb{R}^n$, we have
\[
 (1-|t|L)|x-y|
 \le |F_t(x)-F_t(y)|
 \le (1+|t|L)|x-y|.
\]
Thus $F_t:E\to F_t(E)$ is bi-Lipschitz. For $x \neq y$, write
\[
 k_t(x,y)=|F_t(x)-F_t(y)|^{-p},\qquad k=k_0.
\]
This gives
\[
 (1+|t|L)^{-p}k\le k_t\le (1-|t|L)^{-p}k.
\]

For a kernel \(h\) and
a measure \(\lambda\in\Prob(E)\), write
\[
 Q_h(\lambda)=\iint_{E\times E}h(x,y)\,d\lambda(x)\,d\lambda(y).
\]
Pulling the equilibrium measure of \(F_tE\) back to \(E\), set
\(\lambda_t=(F_t^{-1})_*\lambda_{F_tE}\). By change of variables, we find
\[
 I_t:=\Energy(F_tE)
 =\min_{\lambda\in\Prob(E)}Q_{k_t}(\lambda)
 =Q_{k_t}(\lambda_t).
\]
Taking minima in the kernel bounds and then applying the lower
kernel bound to \(\lambda_t\), we obtain
\[
 \frac{I_0}{(1+|t|L)^p}\le I_t\le\frac{I_0}{(1-|t|L)^p},
 \qquad
 I_0\le Q_k(\lambda_t)\le(1+|t|L)^p I_t.
\]
Hence \(I_t\to I_0\) and \(Q_k(\lambda_t)\to I_0\).
Since \(E\) is compact and \(Q_k\) is weakly lower semicontinuous,
every weak limit point of \(\lambda_t\) minimizes \(Q_k\) on
\(\Prob(E)\). Uniqueness of the equilibrium measure gives
\(\lambda_t\rightharpoonup\lambda_E\).

For \(x\ne y\), Taylor's formula gives
\[
 k_t=k+t\ell+R_t,\qquad
 \ell(x,y)=-p\frac{(X(x)-X(y))\cdot(x-y)}{|x-y|^{p+2}},
 \qquad |R_t|\le Ct^2k,
\]
where \(C\) depends only on \(p\) and \(L\). Here we used
\(|X(x)-X(y)|\le L|x-y|\) with \(|\ell|\le pLk\).

We now claim that \(Q_\ell(\lambda_t)\to Q_\ell(\lambda_E)\).
Choose \(M>pL\). The kernels \(Mk\pm\ell\) are continuous off
the diagonal and bounded below by \((M-pL)k\). They are therefore
nonnegative and lower semicontinuous on \(E\times E\) when assigned
the value \(+\infty\) on the diagonal. Since
\(\lambda_t^{\otimes2}\rightharpoonup\lambda_E^{\otimes2}\),
lower semicontinuity gives, for each choice of sign, we obtain
\[
 M I_0\pm Q_\ell(\lambda_E)
 \le \liminf_{t\to0}
 \bigl(MQ_k(\lambda_t)\pm Q_\ell(\lambda_t)\bigr).
\]
As \(Q_k(\lambda_t)\to I_0\), the claim holds.

Finally, \(\lambda_t\) minimizes \(Q_{k_t}\) and \(\lambda_E\)
minimizes \(Q_k\). Thus
\[
 Q_{k_t-k}(\lambda_t)
 \le I_t-I_0
 \le Q_{k_t-k}(\lambda_E),
\]
where the kernel differences are taken off the diagonal.
By the Taylor's estimate and the convergence just proved, both bounds
equal \(tQ_\ell(\lambda_E)+o(|t|)\). Thus
\[
 I_t=I_0+tQ_\ell(\lambda_E)+o(|t|).
\]
Since \(\Capa(F_tE)=I_t^{-1}\), differentiation at \(t=0\) yields
\[
 D\Capa(E)[X]=-\Capa(E)^2Q_\ell(\lambda_E).
\]
Substituting the expression for \(\ell\) proves
\eqref{eq:kernel-variation}.
\end{proof}

\begin{proposition}\label{prop:radial}
For $K\in\Ko$, there is a finite positive Radon measure $\Lambda_K$ supported on $\partial K$ such that
\begin{equation}\label{eq:Lambda}
 D\Capa(K)[\varphi(x)x]=\int_{\partial K}\varphi\,d\Lambda_K
 \quad {\rm for} \ \varphi\in C_c^1(\R^n),
 \qquad \Lambda_K(\partial K)=(n-2s)\Capa(K).
\end{equation}
\end{proposition}

\begin{proof}
Set \(p=n-2s\). For \(\varphi\in C_c^1(\R^n)\), define
\[
 F_t(x)=(1+t\varphi(x))x,
 \qquad T_K(\varphi)=D\Capa(K)[\varphi(x)x].
\]
By Lemma~\ref{lem:kernel}, \(T_K\) is well defined and linear.

Choose \(R>0\) such that \(K\subset RB\). For each
\(\theta\in\Sphere\), the map \(r\mapsto r(1+t\varphi(r\theta))\)
is strictly increasing on \([0,R]\) for all sufficiently small
\(|t|\), uniformly in \(\theta\). Indeed, its derivative is
\[
 1+t\bigl(\varphi(r\theta)+r\nabla\varphi(r\theta)\cdot\theta\bigr),
\]
where $\varphi(r\theta)+r\nabla\varphi(r\theta)\cdot\theta$
is uniformly bounded.
Thus the
radial interval of \(F_tK\) in direction \(\theta\) has outer
endpoint \(F_t(\varrho_K(\theta)\theta)\).

Let \(m=\min_{\partial K}\varphi\) and
\(M=\max_{\partial K}\varphi\). Comparing the radial endpoints
gives, for all sufficiently small \(t>0\), we have
\[
 (1+tm)K\subset F_tK\subset(1+tM)K.
\]
By the monotonicity and homogeneity of Riesz capacity, there is
\[
 (1+tm)^p\Capa(K)\le\Capa(F_tK)\le(1+tM)^p\Capa(K).
\]
Subtracting \(\Capa(K)\), dividing by \(t\), and letting
\(t\rightarrow0^+\), we obtain
\[
 p\Capa(K)\min_{\partial K}\varphi
 \le T_K(\varphi)
 \le p\Capa(K)\max_{\partial K}\varphi.
\]
It follows that \(T_K(\varphi)\) depends only on
\(\varphi|_{\partial K}\) and defines a bounded positive linear
functional on the restrictions of \(C_c^1(\R^n)\) to \(\partial K\).
These restrictions are dense in \(C(\partial K)\) by the
Stone-Weierstrass theorem. Hence \(T_K\) extends to a positive
linear functional on \(C(\partial K)\). The Riesz representation
theorem gives a finite positive Radon measure \(\Lambda_K\) on
\(\partial K\) such that
\[
 T_K(\varphi)=\int_{\partial K}\varphi\,d\Lambda_K, \quad {\rm for}
  \ \varphi\in C_c^1(\R^n).
\]
Taking \(\varphi\in C_c^1(\R^n)\) equal to one on \(\partial K\)
in the preceding bounds gives
\(\Lambda_K(\partial K)=p\Capa(K)\). This completes the proof.
\end{proof}

Building on the above results, we obtain the following lemma.

\begin{lemma}\label{lem:radial-continuity}
Let $K_j,K\in\Ko$ and suppose that $K_j\to K$ in
Hausdorff distance. Then
\[
 \Lambda_{K_j}\rightharpoonup\Lambda_K.
\]
Moreover, the equilibrium probability measures satisfy
\[
 \lambda_{K_j}\rightharpoonup\lambda_K,
 \qquad
 \Energy(\lambda_{K_j})
 \longrightarrow\Energy(\lambda_K).
\]
\end{lemma}
\begin{proof}
Set \(p=n-2s\). Choose \(r>0\) such that \(rB\subset K\), and let
\[
 d_j=d_H(K_j,K)=\|h_{K_j}-h_K\|_\infty,
 \qquad \varepsilon_j=d_j/r.
\]
Since \(h_K\ge r\) and \(\varepsilon_j\to0\), we find, for all sufficiently large \(j\),
\[
 (1-\varepsilon_j)K\subset K_j\subset(1+\varepsilon_j)K.
\]
By the monotonicity and homogeneity of Riesz capacity, we obtain
\[
 (1-\varepsilon_j)^p\Capa(K)
 \le \Capa(K_j)
 \le (1+\varepsilon_j)^p\Capa(K).
\]
Thus \(\Capa(K_j)\to\Capa(K)\). Writing
\(\lambda_j=\lambda_{K_j}\), we also have
\[
 \Energy(\lambda_j)=\Capa(K_j)^{-1}
 \longrightarrow \Capa(K)^{-1}=\Energy(\lambda_K).
\]

Let \(Q\) be a closed ball containing \(K\) and all \(K_j\).
The probability measures \(\lambda_j\) are supported in \(Q\).
If \(\lambda\) is a subsequential weak limit, due to \(\operatorname{dist}(x,K)\le d_j\) on \(K_j\), then
\[
 \int_Q \operatorname{dist}(x,K)\,d\lambda(x)=0.
\]
This implies that \(\lambda\in\Prob(K)\). By lower semicontinuity of Riesz energy
and the minimizing property of \(\lambda_K\),
\[
 \Energy(\lambda_K)\le \Energy(\lambda)
 \le \lim_{j\to\infty}\Energy(\lambda_j)=\Energy(\lambda_K).
\]
Uniqueness of the equilibrium measure gives \(\lambda=\lambda_K\).
By compactness of \(\Prob(Q)\), it follows that
\(\lambda_j\rightharpoonup\lambda_K\).

Fix \(X\in C_c^1(\R^n;\R^n)\). For \(x\ne y\), set
\[
 k(x,y)=|x-y|^{-p},\qquad
 b_X(x,y)=\frac{(X(x)-X(y))\cdot(x-y)}{|x-y|^{p+2}}.
\]
Since \(|b_X|\le\Lip(X)k\), the integral
\[
 B_X(\lambda)=\iint_{Q\times Q}b_X(x,y)\,d\lambda(x)\,d\lambda(y)
\]
is finite for every probability measure \(\lambda\) on \(Q\) of
finite energy. 

Choose \(M>\Lip(X)\). Both kernels \(Mk\pm b_X\) are continuous
off the diagonal and bounded below by \((M-\Lip(X))k\). Hence they
are nonnegative and lower semicontinuous on \(Q\times Q\) when
assigned the value \(+\infty\) on the diagonal. Since
\(\lambda_j^{\otimes2}\rightharpoonup\lambda_K^{\otimes2}\), we further get
\[
 M\Energy(\lambda_K)\pm B_X(\lambda_K)
 \le \liminf_{j\to\infty}
 \bigl(M\Energy(\lambda_j)\pm B_X(\lambda_j)\bigr).
\]
Using \(\Energy(\lambda_j)\to\Energy(\lambda_K)\) and taking
both signs, we obtain \(B_X(\lambda_j)\to B_X(\lambda_K)\).
Applying ~\eqref{eq:kernel-variation} and the convergence of Riesz capacities, we find
\[
 D\Capa(K_j)[X]\longrightarrow D\Capa(K)[X].
\]
Taking \(X(x)=\varphi(x)x\) in this formula and applying
Proposition~\ref{prop:radial}, we obtain
\[
 \int_{\R^n}\varphi\,d\Lambda_{K_j}
 \longrightarrow
 \int_{\R^n}\varphi\,d\Lambda_K
 \qquad\text{for every }\varphi\in C_c^1(\R^n).
\]
All these measures are supported in \(Q\), and their masses are
uniformly bounded since \(\Lambda_{K_j}(Q)=p\Capa(K_j)\).
The restrictions of \(C_c^1(\R^n)\) to \(Q\) are dense in \(C(Q)\),
so the convergence extends to every \(f\in C_b(\R^n)\).
This proves \(\Lambda_{K_j}\rightharpoonup\Lambda_K\).
\end{proof}

\subsection{Boundary behavior of Riesz capacitary potentials}\label{sub:normal-traces}


 \begin{proposition}\label{prop:radial-density}
For every $K\in\Ko$, the radial variation measure $\Lambda_K$
is given by
\begin{equation}\label{eq:smooth-Lambda}
 d\Lambda_K(x)
 =\gamma_{n,s}(x\cdot\nu_K(x))q_K(x)^2\,d\mathcal{H}^{n-1}(x),
\end{equation}
where the density is understood $\mathcal{H}^{n-1}$-almost everywhere
on $\partial K$. In particular,
\begin{equation}\label{eq:noconcentration}
 \Lambda_K(\sigma_K)=0.
\end{equation}
\end{proposition}

We first establish \eqref{eq:smooth-Lambda} in the smooth case.

\begin{lemma}\label{lem:smooth-density}
Let $K\in\Ko$ have $C^\infty$ boundary and positive Gauss curvature. Then \eqref{eq:smooth-Lambda} holds.
\end{lemma}

\begin{proof}
Write \(h=h_K\) and \(p=n-2s\). For \(g\in C^\infty(\Sphere)\),
let \(K_t=[h+tg]\). Since \(\nabla_{\Sphere}^2h+hI\) is positive
definite, \(h+tg\) is the support function of a smooth convex body
with positive Gauss curvature for all sufficiently small \(|t|\).

Fix \(\theta\in\Sphere\), and write
\[
 x_t=\rho_t(\theta)\theta\in\partial K_t,
 \qquad u_t=\nu_{K_t}(x_t).
\]
Both \(\rho_t(\theta)\) and \(u_t\) depend smoothly on
\((\theta,t)\). Indeed, the inverse Gauss map
\[
 z_t(u)=(h+tg)(u)u+\nabla_{\Sphere}(h+tg)(u)
\]
is smooth, and \(u\mapsto z_t(u)/|z_t(u)|\) is a diffeomorphism
of \(\Sphere\), since \(0\in\operatorname{int}K_t\) and
\(\partial K_t\) has positive Gauss curvature.

Set \(x=x_0\) and \(u=u_0\). Differentiating
\[
 \rho_t(\theta)\theta\cdot u_t=(h+tg)(u_t)
\]
at \(t=0\) gives
\[
 \dot\rho_0(\theta)\,\theta\cdot u=g(u),
\]
where $\dot\rho_0(\theta):=\frac{d}{dt}\rho_t(\theta)\Big|_{t=0}$. Here the terms containing \(\dot u_0\) cancel because
\(x=h(u)u+\nabla_{\Sphere}h(u)\) and \(\dot u_0\cdot u=0\).
Consequently,
\[
 \frac{\dot\rho_0(\theta)}{\rho_0(\theta)}
 =a_g(x),
 \qquad
 a_g(x):=\frac{g(\nu_K(x))}{x\cdot\nu_K(x)}.
\]

Extend \(a_g\) from \(\partial K\) to a function in
\(C_c^\infty(\R^n)\), and put \(A_t=(\operatorname{Id}+t a_g(x)x)K\).
For small \(|t|\), the radial function of \(A_t\) is
\(\rho_0(\theta)(1+t a_g(x))\). By Taylor's formula and compactness
of \(\Sphere\), it differs from \(\rho_t(\theta)\) by \(O(t^2)\),
uniformly in \(\theta\). Since \(\min_{\Sphere}\rho_0>0\), it follows
that, for some \(C>0\),
\[
 (1-Ct^2)A_t\subset K_t\subset(1+Ct^2)A_t.
\]
Monotonicity and homogeneity of Riesz capacity give
\(\Capa(K_t)=\Capa(A_t)+O(t^2)\). Proposition~\ref{prop:radial}
therefore yields
\[
 \mathcal D_K(g)
 :=\left.\frac{d}{dt}\Capa([h+tg])\right|_{t=0}
 =\int_{\partial K}
   \frac{g(\nu_K(x))}{x\cdot\nu_K(x)}\,d\Lambda_K(x).
\]

If \(g\) is the support function of a smooth convex body with
positive Gauss curvature, the variational formula from
\cite[Theorem~1.1]{Zhang2025}, with the normalization
\eqref{eq:capacity}, gives
\[
 \mathcal D_K(g)
 =\beta_{n,s}\int_{\partial K}g(\nu_K(x))q_K(x)^2\,d\mathcal{H}^{n-1}(x).
\]
Taking \(K=B\) and \(g=1\),
 we obtain
\[
 \beta_{n,s}
 =\frac{p\Capa(B)}{n\omega_n q_B^2}
 =\gamma_{n,s}.
\]
For arbitrary \(g\in C^\infty(\Sphere)\), choose a constant \(a>0\)
large enough that \((g+a)\) is positive and
\(\nabla_{\Sphere}^2(g+a)+(g+a)I\) is positive definite.
Applying the formula to the support functions \(g+a\) and \(a\), then we have
\begin{equation}\label{eq:smooth-all-directions}
 \mathcal D_K(g)
 =\gamma_{n,s}\int_{\partial K}
   g(\nu_K(x))q_K(x)^2\,d\mathcal{H}^{n-1} (x).
\end{equation}

Now given \(\varphi\in C^\infty(\partial K)\), take
\[
 g(u)=h(u)\varphi(x_K(u)),
\]
where \(x_K\) is the inverse Gauss map. Then
\(g(\nu_K(x))=(x\cdot\nu_K(x))\varphi(x)\). Comparing the two
expressions for \(\mathcal D_K(g)\), we obtain
\[
 \int_{\partial K}\varphi\,d\Lambda_K
 =\gamma_{n,s}\int_{\partial K}
   \varphi(x)(x\cdot\nu_K(x))q_K(x)^2\, d\mathcal{H}^{n-1}(x).
\]
Since \(q_K\) is continuous on the smooth boundary
\cite{RSBoundary2014,Zhang2025}, both measures are finite.
Density of \(C^\infty(\partial K)\) in \(C(\partial K)\)
now gives \eqref{eq:smooth-Lambda}.
\end{proof}

\begin{lemma}\label{lem:tangent}
Let $K\in\mathcal{K}^n$, and let $x\in\partial K$, and $\nu$ be an outer 
unit normal to $K$ at $x$. Then the limit
\[
 q_K(x;\nu):=\lim_{t\rightarrow 0^+}
 \frac{v_K(x+t\nu)}{t^s}
\]
exists in $(0,\infty]$. For every $b>0$,
\begin{equation}\label{eq:ball-trace}
 q_K(x;\nu)
 =c_{n,s}^{P}(2b)^s
 \int_{\{z\in\R^n:\,|z-b\nu|>b\}}
 \frac{v_K(x+z)}
 {(|z-b\nu|^2-b^2)^s|z|^n}\,dz,
 \qquad
 c_{n,s}^{P}
 =\frac{\Gamma(n/2)\sin(\pi s)}{\pi^{n/2+1}}.
\end{equation}
If $\overline{B_a(x-a\nu)}\subset K$ for some $a>0$, then
the integral in \eqref{eq:ball-trace} is finite and
\[
 0<q_K(x;\nu)\le a^{-s}q_B.
\]
\end{lemma}
\begin{proof}
Fix \(b>0\) and set
\[
 D=B_b(x+b\nu),\qquad
 \Omega_{b,\nu}=\{z\in\R^n:|z-b\nu|>b\}.
\]
Since \(\nu\) is a normal at \(x\), the ball \(D\) lies
in \(\R^n\setminus K\). Applying the Poisson formula for a ball
\cite[Section~2, Eq. (1)]{BB2004} to \(v_K\) in \(D\), we obtain
for \(0<t<b\),
\[
 \frac{v_K(x+t\nu)}{t^s}
 =c_{n,s}^{P}(2b-t)^s
 \int_{\Omega_{b,\nu}}
 \frac{v_K(x+z)}
      {(|z-b\nu|^2-b^2)^s\,|z-t\nu|^n}\,dz.
\]
Here we used \(b^2-|t\nu-b\nu|^2=t(2b-t)\).

Denote by \(I_b\) the integral on the right-hand side of
\eqref{eq:ball-trace}, without the coefficient. For
\(z\in\Omega_{b,\nu}\), we have \(2b\,z\cdot\nu\le |z|^2\), so
\begin{equation}\label{eq:kernel-domination}
 |z-t\nu|^2
 \ge (1-t/b)|z|^2+t^2
 \ge \tfrac12|z|^2
 \qquad {\rm for}\ 0<t<b/2.
\end{equation}
If \(I_b<\infty\), this bound and dominated convergence theorem give
\[
 \lim_{t\rightarrow 0^+}\frac{v_K(x+t\nu)}{t^s}
 =c_{n,s}^{P}(2b)^s I_b.
\]
If \(I_b=\infty\), Fatou's lemma gives the same equality with
limit \(+\infty\). Since \(v_K(y)\to1\) as \(|y|\to\infty\),
we have \(I_b>0\). This proves \eqref{eq:ball-trace} and the
existence of \(q_K(x;\nu)\) in \((0,\infty]\).

Now suppose \(A=\overline{B_a(x-a\nu)}\subset K\).
Lemma~\ref{lem:potential-comparison} gives \(v_K\le v_A\)
quasi-everywhere, hence almost everywhere. Moreover, we have
\[
 v_A(x+t\nu)=v_B((1+t/a)\nu),\qquad
 q_A(x;\nu)=a^{-s}q_B<\infty,
\]
where finiteness follows from boundary regularity for the unit ball
\cite{RSBoundary2014,Zhang2025}. Applying \eqref{eq:ball-trace}
to \(K\) and \(A\) and comparing their integrands gives
\[
 0<q_K(x;\nu)\le q_A(x;\nu)=a^{-s}q_B.
\]
In particular, \(I_b<\infty\).

The integrand in \eqref{eq:ball-trace} is therefore bounded above by
the integrable function obtained by replacing $v_K$ with $v_A$.  After translation and rotation to \(x=0\) and
\(\nu=e_n\), this dominating function depends only on \(a,b,n,s\).
\end{proof}

\begin{lemma}\label{lem:trace-continuity}
Let $K_j$ and $K$ be convex bodies such that $K_j\to K$.
For each $j$, let $x_j\in\partial K_j$, and let $\nu_j$ be an outer unit normal to $K_j$ at $x_j$. Suppose that $ x_j\to x, \nu_j\to\nu,$
and that there is a fixed $a>0$ such that
\[
 \overline{B_a(x_j-a\nu_j)}\subset K_j,
 \qquad\text{for every }j.
\]
Then $x\in\partial K$, $\nu$ is an outer unit
normal to $K$ at $x$, and
\[
 q_{K_j}(x_j;\nu_j)\longrightarrow q_K(x;\nu).
\]
All these traces are positive and finite.
\end{lemma}

\begin{proof}
Choose rotations \(O_j,O\in SO(n)\) (where $SO(n)$ is the special orthogonal group in \(n\) dimensions) such that
\(O_je_n=\nu_j\), \(Oe_n=\nu\), and \(O_j\to O\). Set
\[
\widetilde{K}_j=O_j^{-1}(K_j-x_j),\qquad \widetilde{K}=O^{-1}(K-x),\qquad
 A=\overline{B_a(-ae_n)}.
\]
Then \(\widetilde{K}_j\to \widetilde{K}\) in Hausdorff distance. By the assumption, one sees
\[
 A\subset \widetilde{K}_j\subset\{z:z\cdot e_n\le0\}.
\]
 Since \(o\in A\), it follows
that \(o\in\partial \widetilde{K}\) and that \(e_n\) is a supporting normal
to \(\widetilde{K}\) at \(o\). Thus \(x\in\partial K\) and \(\nu\) is a
supporting normal to \(K\) at \(x\). By invariance under rigid
motions, it remains to prove
\[
 q_{\widetilde{K}_j}(o;e_n)\longrightarrow q_{\widetilde{K}}(o;e_n).
\]
Lemma~\ref{lem:tangent} gives positivity and the common upper
bound \(a^{-s}q_B\) for all these traces.

We first show that \(v_{\widetilde{K}_j}\to v_{\widetilde{K}}\) almost everywhere.
Let \(c=-ae_n\) and \(\varepsilon_j=d_H(\widetilde{K}_j,\widetilde{K})/a\).
Since \(aB\subset \widetilde{K}-c\), for all sufficiently large \(j\),  we obtain
\[
 c+(1-\varepsilon_j)(\widetilde{K}-c)
 \subset \widetilde{K}_j
 \subset c+(1+\varepsilon_j)(\widetilde{K}-c).
\]
By Lemma~\ref{lem:potential-comparison} and scaling of the
capacitary potential, we have
\[
 v_{\widetilde{K}}\!\left(c+\frac{z-c}{1+\varepsilon_j}\right)
 \le v_{{\widetilde{K}}_j}(z)\le
 v_{\widetilde{K}}\!\left(c+\frac{z-c}{1-\varepsilon_j}\right).
\]
Since \(v_{\widetilde{K}}\) is continuous off \(\partial \widetilde{K}\) and
\(\partial \widetilde{K}\) has Lebesgue measure zero, both bounds converge
to \(v_{\widetilde{K}}(z)\) for almost every \(z\).

Set
\[
 \Omega=\{z:|z-e_n|>1\},\qquad
 P(z)=\frac{1}{(|z-e_n|^2-1)^s|z|^n},\qquad
 C_{n,s}=2^s c_{n,s}^{P}.
\]
Using ~\eqref{eq:ball-trace} with \(b=1\), we have
\[
 q_{{\widetilde{K}}_j}(0;e_n)=C_{n,s}\int_\Omega v_{{\widetilde{K}}_j}(z)P(z)\,dz.
\]
Since \(A\subset \widetilde{K}_j\), we have \(0\le v_{{\widetilde{K}}_j}\le v_A\)
almost everywhere. Applying the same formula to \(A\) gives
\[
 \int_\Omega v_A(z)P(z)\,dz
 =\frac{q_A(0;e_n)}{C_{n,s}}
 =\frac{a^{-s}q_B}{C_{n,s}}<\infty.
\]
Dominated convergence theorem and \eqref{eq:ball-trace} for \(\widetilde{K}\)
therefore yield
\[
 \lim_{j\to\infty}q_{{\widetilde{K}}_j}(0;e_n)
 =C_{n,s}\int_\Omega v_{\widetilde{K}}(z)P(z)\,dz
 =q_{\widetilde{K}}(0;e_n).
\]
\end{proof}

\begin{lemma}\label{lem:inner-ae}
Let $K$ be a convex body in $\R^n$. For
$\mathcal{H}^{n-1}$-almost every $x\in\partial K$, the outer unit
normal $\nu_K(x)$ is unique, and there exists $a_x>0$
such that
\[
 \overline{B_{a_x}(x-a_x\nu_K(x))}\subset K.
\]
\end{lemma}
\begin{proof}
Cover \(\partial K\) by finitely many  neighborhoods
in which, after a rigid motion, \(K\) is the epigraph of a convex
Lipschitz function \(g\). By Aleksandrov's theorem
\cite[Section~6.4]{EG2015}, \(g\) is twice differentiable almost
everywhere. Since the graph map \(y\mapsto(y,g(y))\) is Lipschitz,
the exceptional set in each chart has zero \(\mathcal{H}^{n-1}\)-measure.
It therefore suffices to prove the assertion at a point of twice
differentiability.

Translate this point to the origin and write \(\xi=Dg(0)\) and
\(m=\sqrt{1+|\xi|^2}\). The unique outer unit normal is
\(\nu=(\xi,-1)/m\). By the second-order expansion of \(g\), there
are \(C,r>0\) such that \(B_r(0)\) lies in the
neighborhood and
\[
 g(y)\le \xi\cdot y+C|y|^2 \qquad {\rm for} \  |y|<r.
\]
Choose \(a>0\) so that \(2a<r\) and \(m/(2a)\ge C\).

If \(w=(y,z)\in\overline{B_a(-a\nu)}\), then \(|w|\le 2a<r\).
Expanding \(|w+a\nu|^2\le a^2\) gives
\[
 z-\xi\cdot y
 =-m\,w\cdot\nu
 \ge \frac{m}{2a}|w|^2
 \ge C|y|^2.
\]
Thus \(z\ge g(y)\), so \(w\in K\). Hence
\(\overline{B_a(-a\nu)}\subset K\), completing the proof.
\end{proof}

\begin{remark}\label{rem:trace-scope}
Let $x\in\partial K$ and let $\nu$ be an outer unit normal 
to $K$ at $x$. Since $(x-y)\cdot\nu\geq0$ for every $y\in K$,
we have
\[
 |x+t\nu-y|^2
 =|x-y|^2+2t(x-y)\cdot\nu+t^2
 \geq t^2,
 \qquad t>0,
\]
with equality when $y=x$. Hence
\[
 \dist(x+t\nu,K)=t,\qquad t>0.
\]
In particular, the normal trace in \eqref{eq:trace} can be
written as
\[
 q_K(x)=\lim_{t\to0^+}
 \frac{v_K(x+t\nu_K(x))}
 {\dist(x+t\nu_K(x),K)^s}
\]
at every boundary point with a unique outer unit normal.

By Lemmas~\ref{lem:tangent} and~\ref{lem:inner-ae},
for $\mathcal{H}^{n-1}$-almost every $x\in\partial K$,
\[
 0<q_K(x)\leq a_x^{-s}q_B<\infty,
\]
where $a_x$ is the radius of an interior tangent ball at $x$. Moreover, the continuity of $\nu_K$ on $\partial'K$
and \eqref{eq:trace} imply that $q_K$ is Borel measurable
on $\partial'K$. However,
since $a_x$ need not be bounded away from zero, this estimate
alone does not imply that $q_K\in L^2(\partial K,\mathcal{H}^{n-1})$.
The square integrability of $q_K$ and the corresponding uniform
estimates will be established in the following parts.
\end{remark}

\subsection{Properties of boundary weights}\label{sub:boundary-weights}
Let $K$ be a convex body satisfying \eqref{eq:class}.
For each $z\in\partial K$, choose an outer unit normal $\nu_z$ and set
\begin{equation}\label{eq:canonical-corkscrew}
 \Delta_\ell(z)=\partial K\cap B_\ell(z),
 \qquad A_\ell(z)=z+\ell\nu_z \qquad {\rm for} \ \ell>0.
\end{equation}
By Remark~\ref{rem:trace-scope}, $\dist(A_\ell(z),K)=\ell$.
In the next two lemmas, we take $0<\ell<\ell_*$, where
$\ell_*\in(0,1]$ depends only on $n,s,\kappa$ and is chosen so that
\eqref{eq:uniform-area} and the Harnack chain estimate following it apply.
\begin{lemma}\label{lem:lower}
If $\partial K$ is smooth, there exists $c=c(n,s,\kappa)>0$
such that for every $z\in\partial K$
and $0<\ell<\ell_*$,
\begin{equation}\label{eq:lower}
 q_K(x)\ge c\,\frac{v_K(A_\ell(z))}{\ell^s}
 \qquad\text{for every }x\in\Delta_\ell(z).
\end{equation}
Moreover, there exists a constant $c_0=c_0(n,s)>0$
such that
\begin{equation}\label{eq:global-trace-lower}
 q_K(x)\ge c_0,
 \qquad\text{for every }x\in\partial K.
\end{equation}
\end{lemma}
\begin{proof}
Fix $x\in\partial K$ and $b>0$. Set
\[
 D_b=B_b(A_b(x))\subset\R^n\setminus K.
\]
By the Poisson formula, we have
\[
 v_K(A_b(x))
 =c_{n,s}^{P}b^{2s}
 \int_{\R^n\setminus\overline{D_b}}
 \frac{v_K(y)}
 {(|y-A_b(x)|^2-b^2)^s|y-A_b(x)|^n}\,dy.
\]
Since
\[
 |y-x|\leq |y-A_b(x)|+b
 \leq 2|y-A_b(x)|,
 \qquad y\notin\overline{D_b},
\]
it follows from \eqref{eq:ball-trace} that
\begin{equation}\label{eq:trace-point-lower}
 q_K(x)\geq 2^{s-n}b^{-s}v_K(A_b(x)).
\end{equation}

For $x\in\Delta_\ell(z)$, we have
\[
 A_\ell(x),A_\ell(z)\in B_{2\ell}(z),
 \qquad
 \dist(A_\ell(x),K)=\dist(A_\ell(z),K)=\ell.
\]
By the Harnack-chain estimate following
\eqref{eq:uniform-area}, for $0<\ell<\ell_*$, we obtain
\[
 v_K(A_\ell(x))\geq c\,v_K(A_\ell(z))
\]
Combining this with
\eqref{eq:trace-point-lower} for $b=\ell$
yields \eqref{eq:lower}.

To prove \eqref{eq:global-trace-lower}, choose $R>2$,
depending only on $n,s$, such that
\[
 v_B(y)\geq\frac12
 \qquad\text{for } |y|\geq R-1.
\]
Since $K\subset B$, Lemma~\ref{lem:potential-comparison}
and continuity give $v_K\geq v_B$ in $\R^n\setminus B$.
For every $x\in\partial K$,
\[
 |A_R(x)|\geq R-|x|\geq R-1.
\]
Hence, by \eqref{eq:trace-point-lower},
\[
 q_K(x)
 \geq 2^{s-n}R^{-s}v_K(A_R(x))
 \geq 2^{s-n}R^{-s}v_B(A_R(x))
 \geq 2^{s-n-1}R^{-s}.
\]
This completes the proof.
\end{proof}

\begin{lemma}\label{lem:upper}
There exists $C=C(n,s,\kappa)>0$ such that
\begin{equation}\label{eq:upper}
 \frac{1}{\mathcal{H}^{n-1}(\Delta_\ell(z))}
 \int_{\Delta_\ell(z)} q_K^2\,d\mathcal{H}^{n-1}
 \le C\,\frac{v_K(A_\ell(z))^2}{\ell^{2s}}.
\end{equation}
\end{lemma}
\begin{proof}
We first show that if a convex body $L$ contains a ball $(a+\rho B)$,
then
\begin{equation}\label{eq:global-trace-inequality}
 \gamma_{n,s}\rho\int_{\partial L}q_L^2\,d\mathcal{H}^{n-1}
 \le (n-2s)\Capa(L).
\end{equation}
Translate $a$ to the origin and write $p=n-2s$. Choose smooth convex
bodies $L_j$ of positive Gauss curvature such that
\[
 (1-\delta_j)L\subset L_j\subset(1+\delta_j)L,
 \qquad 0<\delta_j<1,\quad\delta_j\downarrow0.
\]
Applying \eqref{eq:smooth-all-directions} with $g=h_{L_j}$ gives
\[
 \gamma_{n,s}\int_{\partial L_j}
 (x\cdot\nu_{L_j}(x))q_{L_j}(x)^2\,d\mathcal{H}^{n-1}(x)
 =\left.\frac{d}{dt}\Capa((1+t)L_j)\right|_{t=0}
 =p\Capa(L_j).
\] 

For almost every $u\in\Sphere$, $x=r_L(u)$ has a unique outer
normal, because $r_L$ is bi-Lipschitz. Thus
\[
 x_j=r_{L_j}(u)\to x,\qquad \nu_j=\nu_{L_j}(x_j)\to\nu_L(x),
\]
since every limit point of $\nu_j$ supports $L$ at $x$.
By Lemma~\ref{lem:potential-comparison}, one sees
\[
 v_L\!\left(\frac{y}{1+\delta_j}\right)
 \le v_{L_j}(y)
 \le v_L\!\left(\frac{y}{1-\delta_j}\right).
\]
Thus $v_{L_j}\to v_L$ locally uniformly. Choose rotations
$O_j\to O$ with $O_je_n=\nu_j$ and $Oe_n=\nu_L(x)$.
In \eqref{eq:ball-trace}, take $b=1$ and change variables by
$z=O_jw$. The kernel and the region of integration are now fixed.
Since $v_{L_j}(x_j+O_jw)\to v_L(x+Ow)$, Fatou's lemma yields
\[
 q_L(x)\le\liminf_{j\to\infty}q_{L_j}(x_j).
\]
Under radial parametrization,
$(x\cdot\nu_L(x))\,d\mathcal{H}^{n-1}(x)=\varrho_L(u)^n\,du$.
Since $x\cdot\nu_L(x)\ge\rho$, using again Fatou's lemma, we find
\[
 \begin{aligned}
 \gamma_{n,s}\rho\int_{\partial L}q_L^2\,d\mathcal{H}^{n-1}
 &\le \gamma_{n,s}\int_{\Sphere}
       \varrho_L^n(q_L\circ r_L)^2\,du\\
 &\le \liminf_{j\to\infty}\gamma_{n,s}\int_{\Sphere}
       \varrho_{L_j}^n(q_{L_j}\circ r_{L_j})^2\,du\\
 &=\lim_{j\to\infty}p\Capa(L_j)=p\Capa(L).
 \end{aligned}
\]
Here $(1-\delta_j)^p\Capa(L)\le\Capa(L_j)\le(1+\delta_j)^p\Capa(L)$.

Now set
\[
 \hat{K}=K\cap\overline{B_{4\ell}(z)},\qquad a=(1-\ell)z.
\]
By convexity and \eqref{eq:class},
\[
 a+\kappa\ell B\subset  \hat{K}\subset\overline{B_{4\ell}(z)}.
\]
It follows from \eqref{eq:global-trace-inequality} that
\begin{equation}\label{eq:cut-body-square}
 \int_{\partial  \hat{K}}q_{\hat{K}}^2\,d\mathcal{H}^{n-1}
 \le\frac{p\Capa(\hat{K})}{\gamma_{n,s}\kappa\ell}
 \le C\ell^{n-1-2s}.
\end{equation}
Let $Q_{\nu_z}=\{w\in\R^n:|w|\le4,\ w\cdot\nu_z\le0\}$.
The supporting plane at $z$ gives $\hat{K}\subset z+\ell Q_{\nu_z}$, whence
\[
 v_{\hat{K}}(A_\ell(z))\ge v_{Q_{\nu_z}}(\nu_z)=v_{Q_{e_n}}(e_n)>0.
\]
Since $K$ and $\hat{K}$ agree in $B_{4\ell}(z)$ and
$B_{\ell/2}(A_\ell(z))\subset B_{2\ell}(z)\setminus K$,
\eqref{eq:local-bhp} yields
\[
 v_K(y)\le C v_K(A_\ell(z))v_{\hat{K}}(y)
 \qquad {\rm for} \ y\in B_{2\ell}(z)\setminus K.
\]
For almost every $x\in\Delta_\ell(z)$, the two bodies have the same outer unit
normal. Taking $y=x+t\nu_K(x)$, dividing by $t^s$ and letting
$t\downarrow0$, we obtain
\[
 q_K(x)\le C v_K(A_\ell(z))q_{\hat{K}}(x).
\]
Squaring both sides and integrating over $\Delta_\ell(z)$ gives \eqref{eq:upper}
from \eqref{eq:cut-body-square} and $\mathcal{H}^{n-1}(\Delta_\ell(z))\ge c\ell^{n-1}$.
\end{proof}

\begin{proposition}\label{prop:smoothA1}
Let $K$ be a convex body with smooth boundary satisfying
\eqref{eq:class}. Then 
\[
 \int_{\partial K}q_K(x)^2\,d\mathcal{H}^{n-1}(x)
 \le C(n,s,\kappa).
\]
\end{proposition}
\begin{proof}
Choose \(\ell_*\le1\) so that \eqref{eq:lower}, \eqref{eq:upper},
and \eqref{eq:uniform-area} hold for \(0<\ell<\ell_*\), and set
\(\rho=\ell_*/2\). Write
\(\Delta_r(z)=\partial K\cap B_r(z)\).
All constants below depend only on \(n,s,\kappa\).

For \(z\in\partial K\) and \(0<\ell<\rho\),
\eqref{eq:upper} and \eqref{eq:lower}, applied with the same
point \(A_\ell(z)\), give
\[
 \frac{1}{\mathcal{H}^{n-1}(\Delta_\ell(z))}
 \int_{\Delta_\ell(z)} q_K^2\,d\mathcal{H}^{n-1}
 \le C\,\frac{v_K(A_\ell(z))^2}{\ell^{2s}}
 \le C\,\operatorname*{ess\,inf}_{\Delta_\ell(z)} q_K^2.
\]
To bound the total integral, choose a maximal \(\rho\)-separated
set \(\{z_1,\ldots,z_N\}\subset\partial K\). The balls
\(B_\rho(z_i)\) cover \(\partial K\), and the balls
\(B_{\rho/2}(z_i)\) are disjoint and contained in \(B_2\). Since \(\rho\) is fixed,
we have \(N\le C\).
By \eqref{eq:upper}, at radius \(\rho\), \(v_K\le1\), and from
\eqref{eq:uniform-area}, we obtain
\begin{equation}\label{eq:uniform-total-square}
 \int_{\partial K}q_K^2\,d\mathcal{H}^{n-1}
 \le C\rho^{-2s}\sum_{i=1}^N\mathcal{H}^{n-1}(\Delta_\rho(z_i))
 \le CN\rho^{n-1-2s}
 \le C.
\end{equation}

If \(\ell\ge\rho\), then \eqref{eq:uniform-area} gives
\[
 \mathcal{H}^{n-1}(\Delta_\ell(z))
 \ge \mathcal{H}^{n-1}(\Delta_\rho(z))
 \ge c\rho^{n-1}.
\]
Thus \eqref{eq:uniform-total-square} bounds the average of
\(q_K^2\) over \(\Delta_\ell(z)\) by a uniform constant.

\end{proof}

To apply reverse Hölder estimates on a fixed sphere, we transfer
the boundary measure \(q_K^2\,d\mathcal{H}^{n-1}\) to radial coordinates.
We first record how this change of variables affects the
\(A_1\) constant.

\begin{lemma}
Let \(K\) satisfy \eqref{eq:class}, and let
\(r_K(u)=\varrho_K(u)u\) be its radial parametrization. Its area
Jacobian is given almost everywhere by
\begin{equation}\label{eq:jac}
 J_K(u)=\frac{\varrho_K(u)^{n-1}}
 {u\cdot\nu_K(r_K(u))}.
\end{equation}
For a weight \(w\) on \(\partial K\), set \(b=(w\circ r_K)J_K\).
Then
\[
 w\in A_1(\partial K,d\mathcal{H}^{n-1})
 \quad\Longleftrightarrow\quad
 b\in A_1(\Sphere,du),
\]
and their \(A_1\) constants are comparable up to a factor depending only on \(n,\kappa\).
\end{lemma}

\begin{proof}
Write \(T=r_K\) and \(J=J_K\). By \eqref{eq:class}, \(T\) is
bi-Lipschitz with constant \(L=L(n,\kappa)\), and
\(\kappa^{n-1}\le J\le\kappa^{-1}\) almost everywhere. Hence
\[
 \int_E b\,du=\int_{T(E)}w\,d\mathcal{H}^{n-1}
\]
for every Borel set \(E\subset\Sphere\), and \(T\) preserves
null sets in both directions.

Write \(B_S(u,r)\) for a spherical ball and
\(\Delta(x,r)=\partial K\cap B_r(x)\). If \(B=B_S(u,r)\) and
\(\Delta=\Delta(Tu,Lr)\), then
\[
 T(B)\subset\Delta,\qquad
 T^{-1}(\Delta)\subset B_S(u,L^2r).
\]
The upper bound for \(J\) gives \(\mathcal{H}^{n-1}(\Delta)\le C|B|\). Thus, if \(w\in A_1\),
\[
 \frac1{|B|}\int_B b\,du
 \le C[w]_{A_1}\operatorname*{ess\,inf}_{\Delta}w
 \le C[w]_{A_1}\operatorname*{ess\,inf}_{B}b,
\]
where the last inequality uses the lower bound for \(J\).

Conversely, fix \(\Delta=\Delta(Tu,r)\) and set \(B=B_S(u,Lr)\).
Since
\[
 B_S(u,r/L)\subset T^{-1}(\Delta)\subset B,
\]
the lower bound for \(J\)  gives
\(|B|\le C\mathcal{H}^{n-1}(\Delta)\). If \(b\in A_1\), it follows that
\[
 \frac1{\mathcal{H}^{n-1}(\Delta)}\int_\Delta w\,d\mathcal{H}^{n-1}
 \le C[b]_{A_1}\operatorname*{ess\,inf}_{B}b
 \le C[b]_{A_1}\operatorname*{ess\,inf}_{\Delta}w.
\]
Here the last inequality uses the upper bound for \(J\).
All constants depend only on \(n,\kappa\).
\end{proof}

In particular, for every smooth \(K\) satisfying \eqref{eq:class},
Proposition~\ref{prop:smoothA1} gives
\[
 b_K(u):=q_K(r_K(u))^2J_K(u),
 \qquad [b_K]_{A_1(\Sphere)}\le C(n,s,\kappa).
\]
The area formula also gives
\[
 \int_{\Sphere} b_K(u)\,du
 =\int_{\partial K}q_K^2\,d\mathcal{H}^{n-1}
 \le C(n,s,\kappa).
\]

\begin{lemma}
\label{lem:weights}
Let $K$ belong to the class \eqref{eq:class}, and let
$w\in A_1(\partial K,\mathcal{H}^{n-1})$ with $A_1$ constant at most $A$.
There exist $\eta>0$ and $C\ge1$, depending only on
$n,\kappa,A$, such that
\[
 \left(
 \frac{1}{\mathcal{H}^{n-1}(\Delta)}
 \int_\Delta w^{1+\eta}\,d\mathcal{H}^{n-1}
 \right)^{1/(1+\eta)}
 \le
 \frac{C}{\mathcal{H}^{n-1}(\Delta)}
 \int_\Delta w\,d\mathcal{H}^{n-1}
\]
for every boundary ball
$\Delta=\partial K\cap B_\ell(z)$,
where $z\in\partial K$ and $\ell>0$.
Moreover,
\[
 \|\log w\|_{\BMO}\le 2\log A,
\]
where $\BMO$ denotes the mean-oscillation seminorm
over boundary balls with respect to $\mathcal{H}^{n-1}$.

Let $\{b_j\}\subset A_1(\Sphere)$ satisfy
\[
 \sup_{j\geq1}[b_j]_{A_1(\Sphere)}\leq A_0,
 \qquad
 \sup_{j\geq1}\int_{\Sphere}b_j\,du<\infty.
\]
Then every subsequential weak limit of 
$b_j\,du$ has a density in $L^{1+\eta}(\Sphere)$,
for some $\eta>0$ depending only on $n,A_0$.
If the limiting measure has positive mass, its density
belongs to $A_1(\Sphere)$ with constant at most $A_0$.
If the limiting mass is zero, the density is zero
almost everywhere.
\end{lemma}

\begin{proof}
For a ball \(B\) in a metric measure space \((X,d,\mu)\), write
\(f_B=\mu(B)^{-1}\int_B f\,d\mu\). The radial bi-Lipschitz
bounds and the bounds for \(J_K\) imply that \(\mathcal{H}^{n-1}\) is
doubling on \(\partial K\), with doubling constant depending
only on \(n,\kappa\).

Define $M$ on $(X,d,\mu)$ by $ Mf(x)=\sup_{B\ni x}\frac{1}{\mu(B)}
 \int_B |f|\,d\mu$. Since \([w]_{A_1}\le A\), \(M(w\mathbf 1_B)\le Mw\le Aw\)
almost everywhere on \(B\). The weak reverse H\"older inequality 
\cite[Theorem~1.1]{HPR2012} gives
\[
 \bigl((w^{1+\eta})_\Delta\bigr)^{1/(1+\eta)}
 \le C w_{2\Delta},
\]
where \(\eta>0\) and \(C\) depend only on \(n,\kappa,A\).
Here \(2\Delta\) denotes the boundary ball with the same center
and twice the radius. Since
\[
 w_{2\Delta}\le A\operatorname*{ess\,inf}_{2\Delta}w
 \le A w_\Delta,
\]
this proves the first assertion.

For the BMO estimate, set \(m=\operatorname*{ess\,inf}_\Delta w\).
Then \(0<w_\Delta/A\le m\). The function \(h=\log(w/m)\) is
nonnegative and integrable on \(\Delta\), and Jensen's inequality
gives \(h_\Delta\le\log(w_\Delta/m)\le\log A\). Hence
\[
 \bigl(|\log w-(\log w)_\Delta|\bigr)_\Delta
 =\bigl(|h-h_\Delta|\bigr)_\Delta
 \le 2h_\Delta\le 2\log A.
\]
Taking the supremum over \(\Delta\) proves the stated bound.

Using the reverse H\"older estimate on  \(\Sphere\), we obtain, for \(p=1+\eta_0>1\),
\begin{equation}\label{eq:sphere-high-mass}
 \int_{\Sphere} b_j^p\,du
 \le C\left(\int_{\Sphere} b_j\,du\right)^p,
\end{equation}
where \(\eta_0\) and \(C\) depend only on \(n,A_0\).
Along any subsequence for which \(b_j\,du\rightharpoonup\mu\),
we may pass to a further subsequence such that \(b_j\rightharpoonup b\)
weakly in \(L^p(\Sphere)\). This
gives \(\mu=b\,du\), with \(b\ge0\) almost everywhere.

Fix a spherical ball \(B\) and for every measurable \(E\subset B\),
the \(A_1\) inequality gives
\[
 (b_j)_B\,|E|\le A_0\int_E b_j\,du.
\]
Since \(\mathbf 1_B,\mathbf 1_E\in L^{p'}(\Sphere)\) with $p'=\frac{p}{p-1}$, weak
\(L^p\) convergence yields
\[
 b_B\,|E|\le A_0\int_E b\,du.
\]
It follows that \(b_B\le A_0 b\) almost everywhere on \(B\).
If \(\mu(\Sphere)>0\), taking \(B=\Sphere\) gives
\(b\ge\mu(\Sphere)/(A_0|\Sphere|)>0\) almost everywhere.
Thus \([b]_{A_1(\Sphere)}\le A_0\). If \(\mu(\Sphere)=0\),
then \(b=0\) almost everywhere.
\end{proof}

\subsection{Identification of the radial density}\label{sub:radial-density}
 \begin{lemma}
\label{lem:parallel-fixed}
Let $L$ be a convex body and let $\varepsilon>0$.
After translating $L$, assume that
\[
 \widetilde{L}=L+\varepsilon B\in\Ko.
\]
Then \eqref{eq:smooth-Lambda} holds with $K=\widetilde{L}$. Moreover, if
\[
 rB\subset \widetilde{L}\subset RB
 \qquad\text{for some }0<r<R,
\]
then $q_{\widetilde{L}}^2\in A_1(\partial \widetilde{L},\mathcal{H}^{n-1})$, and there exist
$\eta>0$ and $C<\infty$ such that
\[
 \int_{\partial {\widetilde{L}}}q_{\widetilde{L}}^2\,d\mathcal{H}^{n-1}\le C,
 \qquad
 \int_{\partial \widetilde{L}}q_{\widetilde{L}}^{2+2\eta}\,d\mathcal{H}^{n-1}\le C.
\]
The $A_1$ constant, $\eta$, and $C$ depend only on
$n,s,r,R$. 

\end{lemma}

\begin{proof}
Fix \(\varepsilon>0\) and choose \(0<r<R\) such that
\(rB\subset \widetilde{L}\subset RB\). Let \(L_j\) be smooth convex bodies
with positive Gauss curvature converging to \(L\) in Hausdorff
distance; see \cite{Schneider2014}. Set \(\widetilde{L}_j=L_j+\varepsilon B\).
Then \(\widetilde{L}_j\) also has smooth boundary and positive Gauss curvature,
\(\widetilde{L}_j\to\widetilde{L}\), and, for all sufficiently large \(j\), we have
\[
 (r/2)B\subset \widetilde{L}_j\subset 2RB.
\]

Every \(x\in\partial \widetilde{L}\) has an interior tangent ball of radius
\(\varepsilon\). Indeed, if \(p\) is the nearest point to \(x\)
in \(L\), then \(|x-p|=\varepsilon\) and
\(p+\varepsilon B\subset \widetilde{L}\). Every supporting plane of \(\widetilde{L}\)
at \(x\) supports this ball, so the outer unit normal is
unique and equals \((x-p)/\varepsilon\). The same holds for
\(\widetilde{L}_j\). Thus Lemma~\ref{lem:tangent} gives
\[
 0<q_{\widetilde{L}},\ q_{\widetilde{L}_j}\le q_B\varepsilon^{-s}.
\]

For \(u\in\Sphere\), write \(x_j=r_{{\widetilde{L}}_j}(u)\), \(x=r_{\widetilde{L}}(u)\),
\(\nu_j=\nu_{{\widetilde{L}}_j}(x_j)\), and \(\nu=\nu_{\widetilde{L}}(x)\).
Then \(x_j\to x\).
Moreover, every limit point of \(\nu_j\) supports \(\widetilde{L}\) at \(x\),
as follows by passing to the limit in
\(x_j\cdot\nu_j=h_{{\widetilde{L}}_j}(\nu_j)\). Thus \(\nu_j\to\nu\).
Since all the tangent balls have radius \(\varepsilon\),
Lemma~\ref{lem:trace-continuity} gives
\[
 q_{{\widetilde{L}}_j}(x_j)\longrightarrow q_{\widetilde{L}}(x).
\]

Let \(J_j,J\) be the radial area Jacobians of \({\widetilde{L}}_j,\widetilde{L}\).
By \eqref{eq:jac}, \(J_j\to J\) almost everywhere, and
\(c\le J_j,J\le C\) with constants depending only on \(n,r,R\).
Set
\[
 b_j(u)=q_{{\widetilde{L}}_j}(x_j)^2J_j(u),\qquad
 b(u)=q_{\widetilde{L}}(x)^2J(u).
\]
Since \(\varepsilon\) is fixed, the bound
\(b_j\le Cq_B^2\varepsilon^{-2s}\) and dominated convergence theorem
give \(b_j\to b\) in \(L^1(\Sphere)\).

For \(\varphi\in C_c(\R^n)\),  by Lemma~\ref{lem:smooth-density}, we find
\[
 \int\varphi\,d\Lambda_{{\widetilde{L}}_j}
 =\gamma_{n,s}\int_{\Sphere}
   \varphi(x_j)(x_j\cdot\nu_j)b_j(u)\,du.
\]
The factors \(\varphi(x_j)(x_j\cdot\nu_j)\) are uniformly bounded
and converge pointwise to \(\varphi(x)(x\cdot\nu)\).
Using \(b_j\to b\) in \(L^1\) and
Lemma~\ref{lem:radial-continuity}, we obtain
\[
 \int\varphi\,d\Lambda_{\widetilde{L}}
 =\gamma_{n,s}\int_{\partial \widetilde{L}}
   \varphi(x)(x\cdot\nu_{\widetilde{L}}(x))q_{\widetilde{L}}(x)^2\,d\mathcal{H}^{n-1}(x).
\]
This proves \eqref{eq:smooth-Lambda} for \(\widetilde{L}\).

We now apply Proposition~\ref{prop:smoothA1}
to \({\widetilde{L}}_j/(2R)\), with \(\kappa=r/(4R)\). Scaling back by
\(q_{aK}(ax)=a^{-s}q_K(x)\) and using the radial change of
variables, we obtain
\[
 [b_j]_{A_1(\Sphere)}\le C,\qquad
 \int_{\Sphere} b_j\,du\le C,
\]
where \(C\) depends only on \(n,s,r,R\). The \(L^1\) convergence
gives \(\int_{\Sphere} b\,du\le C\), and this integral is positive
since \(q_{\widetilde{L}}>0\) and \(J>0\) almost everywhere.
Lemma~\ref{lem:weights} therefore gives
\([b]_{A_1(\Sphere)}\le C\). By the radial change of variables,
\[
 [q_{\widetilde{L}}^2]_{A_1(\partial \widetilde{L},\mathcal{H}^{n-1})}\le C,\qquad
 \int_{\partial {\widetilde{L}}}q_{\widetilde{L}}^2\,d\mathcal{H}^{n-1}=\int_{\Sphere} b\,du\le C.
\]
Finally, \eqref{eq:sphere-high-mass} and the lower bound for \(J\)
give, for some \(\eta=\eta(n,s,r,R)>0\),
\[
 \int_{\partial \widetilde{L}}q_{\widetilde{L}}^{2+2\eta}\,d\mathcal{H}^{n-1}
 =\int_{\Sphere} b^{1+\eta}J^{-\eta}\,du
 \le C\left(\int_{\Sphere}b\,du\right)^{1+\eta}
 \le C.
\]
These estimates are uniform in \(\varepsilon\) for fixed \(r,R\).
\end{proof}

Let \(K_\varepsilon=K+\varepsilon B\). After a translation, assume
that \(0\in\operatorname{int}K\). We pass the density formula from
\(\partial K_\varepsilon\) to \(\partial K\) by nearest-point projection. At each point \(x\in\partial K\) with unique outer unit normal, set
\(T_\varepsilon x=x+\varepsilon\nu_K(x)\). By
Lemma~\ref{lem:inner-ae}, for \(\mathcal{H}^{n-1}\)-almost every \(x\),
there is an interior tangent ball of radius \(a_x>0\). Translating
this ball by \(\varepsilon\nu_K(x)\) gives a ball of the same radius
in \(K_\varepsilon\), tangent at \(T_\varepsilon x\) with outer
normal \(\nu_K(x)\). Lemma~\ref{lem:trace-continuity} therefore gives
\begin{equation}\label{eq:traceparallel}
 q_{K_\varepsilon}(T_\varepsilon x)\longrightarrow q_K(x)
 \qquad\text{for \(\mathcal{H}^{n-1}\)-almost every \(x\in\partial K\)}.
\end{equation}

Let \(P_\varepsilon:\partial K_\varepsilon\to\partial K\) be the
nearest-point projection, with tangential Jacobian \(J_\varepsilon\).
Since \(P_\varepsilon\) is \(1\)-Lipschitz, \(0\le J_\varepsilon\le1\)
almost everywhere. Its fiber over \(x\) consists of the points
\(x+\varepsilon u\), where \(u\) is a supporting unit normal at \(x\).
Thus the fiber is \(\{T_\varepsilon x\}\) for \(\mathcal{H}^{n-1}\)-almost
every \(x\). The area formula \cite[Chapter~3]{EG2015} gives
\begin{equation}\label{eq:projection}
 \int_{\partial K_\varepsilon} g(y)J_\varepsilon(y)
       \,d\mathcal{H}^{n-1}(y)
 =
 \int_{\partial K} g(T_\varepsilon x)\,d\mathcal{H}^{n-1}(x)
\end{equation}
for every nonnegative Borel function \(g\) on
\(\partial K_\varepsilon\). Taking \(g=1\) and using continuity
of surface area under Hausdorff convergence, we obtain
\begin{equation}\label{eq:area-excess}
 \int_{\partial K_\varepsilon}(1-J_\varepsilon)
       \,d\mathcal{H}^{n-1}
 =
 \mathcal{H}^{n-1}(\partial K_\varepsilon)
 -\mathcal{H}^{n-1}(\partial K)
 \longrightarrow0.
\end{equation}

For all sufficiently small \(\varepsilon\), the bodies
\(K_\varepsilon\) have common inner and outer radius bounds.
Lemma~\ref{lem:parallel-fixed} and \eqref{eq:projection} therefore
give, for some \(\eta>0\),
\[
 \int_{\partial K}
   |q_{K_\varepsilon}(T_\varepsilon x)|^{2+2\eta}\,d\mathcal{H}^{n-1}(x)
 \le
 \int_{\partial K_\varepsilon}
   q_{K_\varepsilon}^{2+2\eta}\,d\mathcal{H}^{n-1}
 \le C.
\]
Hence the pulled-back squares are uniformly integrable on
\(\partial K\). By \eqref{eq:traceparallel} and Vitali's theorem,
they converge in \(L^1\). Since \(|a-b|^2\le |a^2-b^2|\) for
\(a,b\ge0\), we have
\begin{equation}\label{eq:strong}
 q_{K_\varepsilon}\circ T_\varepsilon\to q_K
 \quad\text{in }L^2(\partial K,\mathcal{H}^{n-1}),
 \qquad
 (q_{K_\varepsilon}\circ T_\varepsilon)^2\to q_K^2
 \quad\text{in }L^1(\partial K,\mathcal{H}^{n-1}).
\end{equation}
On the moving boundary, by H\"older's inequality,  \eqref{eq:area-excess} and \(0\le1-J_\varepsilon\le1\), we find
\begin{equation}\label{eq:defect}
 \int_{\partial K_\varepsilon}
   q_{K_\varepsilon}^2(1-J_\varepsilon)\,d\mathcal{H}^{n-1}
 \le C\left(
   \int_{\partial K_\varepsilon}
      (1-J_\varepsilon)\,d\mathcal{H}^{n-1}
 \right)^{\eta/(1+\eta)}
 \longrightarrow0.
\end{equation}

With the above results in hand, we are now ready to prove Proposition~\ref{prop:radial-density}.

\begin{proof}[Proof of Proposition~\ref{prop:radial-density}
]
Let \(K\in\Ko\), choose \(0<r<R\) such that \(rB\subset K\subset RB\),
and set \(K_\varepsilon=K+\varepsilon B\), \(0<\varepsilon<1\).
By Lemmas~\ref{lem:tangent} and \ref{lem:inner-ae}, the normal
\(\nu_K\) is unique and \(0<q_K<\infty\) at \(\mathcal{H}^{n-1}\)-almost
every point of \(\partial K\).

Let \(\mathcal A=\{y\in\R^n:r\le |y|\le R+1\}\) and fix
\(\Phi\in C(\mathcal A\times\Sphere)\). By \eqref{eq:defect},
inserting the projection Jacobian \(J_\varepsilon\) in the
integral below changes it by \(o(1)\). Hence \eqref{eq:projection}
and \(\nu_{K_\varepsilon}(T_\varepsilon x)=\nu_K(x)\) give
\[
\int_{\partial K_\varepsilon}
   \Phi(y,\nu_{K_\varepsilon}(y))q_{K_\varepsilon}(y)^2
   \,d\mathcal{H}^{n-1}(y)=
 \int_{\partial K}
   \Phi(T_\varepsilon x,\nu_K(x))
   q_{K_\varepsilon}(T_\varepsilon x)^2\,d\mathcal{H}^{n-1}(x)+o(1).
\]
Since \(|T_\varepsilon x-x|=\varepsilon\), uniform continuity
of \(\Phi\) gives uniform convergence of the test factors on
the set of points with unique normal. By \eqref{eq:strong}, the
squared traces converge in \(L^1(\partial K,\mathcal{H}^{n-1})\). Thus
\begin{equation}\label{eq:graph-convergence}
 \int_{\partial K_\varepsilon}
   \Phi(y,\nu_{K_\varepsilon}(y))q_{K_\varepsilon}(y)^2
   \,d\mathcal{H}^{n-1}(y)
 \longrightarrow
 \int_{\partial K}
   \Phi(x,\nu_K(x))q_K(x)^2\,d\mathcal{H}^{n-1}(x).
\end{equation}

Take \(\Phi(y,u)=\varphi(y)(y\cdot u)\) with
\(\varphi\in C_c(\R^n)\). Lemma~\ref{lem:parallel-fixed}
gives the density formula for \(K_\varepsilon\), and
Lemma~\ref{lem:radial-continuity} gives
\(\Lambda_{K_\varepsilon}\rightharpoonup\Lambda_K\).
Therefore \eqref{eq:graph-convergence} yields
\[
 \int_{\partial K}\varphi\,d\Lambda_K
 =
 \gamma_{n,s}\int_{\partial K}
 \varphi(x)(x\cdot\nu_K(x))q_K(x)^2\,d\mathcal{H}^{n-1}(x).
\]
This proves \eqref{eq:smooth-Lambda}. Since \(\mathcal{H}^{n-1}(\sigma_K)=0\), 
\(\Lambda_K(\sigma_K)=0\). This proves Proposition~\ref{prop:radial-density}.

\end{proof}

We can now express the boundary measure in terms of the radial Gauss map. For every bounded Borel function $f$ on $\Sphere$, we have
\begin{equation}\label{eq:spherical-density}
 \int_{\Sphere} f(v)\,d\CM{K}{v}
 =\gamma_{n,s}\int_{\Sphere} f(\alpha_K(u))q_K(r_K(u))^2
          \frac{\varrho_K(u)^n}{h_K(\alpha_K(u))}\,du.
\end{equation}
Equivalently, for Borel $\eta\subset\Sphere$,
\begin{equation}\label{eq:reverse-gauss-measure}
 \CM{K}{\eta}
 =\gamma_{n,s}\int_{\balpha_K^*(\eta)}
       q_K(r_K(u))^2
       \frac{\varrho_K(u)^n}{h_K(\alpha_K(u))}\,du.
\end{equation}

If $\widetilde\Lambda_K=(r_K^{-1})_*\Lambda_K$, the radial-density identity becomes
\begin{equation}\label{eq:radial-gauss-density}
 d\widetilde\Lambda_K(u)
 =\gamma_{n,s}q_K(r_K(u))^2\varrho_K(u)^n\,du.
\end{equation}

\section{ Variational formulas for Riesz capacity}\label{sec:variational-main}
For this section, we fix $n\ge2$ and $0<s<1$.
Recall that
$\widetilde\Lambda_K=(r_K^{-1})_*\Lambda_K$. 
For $\psi\in C(\Sphere)$ and $|t|\|\psi\|_\infty<1$,
define the compact star-shaped set
\begin{equation}\label{eq:radial-family}
 L_{t,\psi}
 =\{ru:u\in\Sphere,\ 0\leq r\leq
 \varrho_K(u)(1+t\psi(u))\}.
\end{equation}

\begin{lemma}
\label{lem:fixed-radial}
Let $K\in\Ko$. For every $\psi\in C(\Sphere)$, we have
\begin{equation}\label{eq:fixed-radial-derivative}
 \lim_{t\to0}
 \frac{\Capa(L_{t,\psi})-\Capa(K)}{t}
 =
 \int_{\Sphere}\psi\,d\widetilde\Lambda_K.
\end{equation}
Moreover, let $\psi,\widetilde\psi\in C(\Sphere)$ satisfy
$ \|\psi\|_\infty,\|\widetilde\psi\|_\infty\le B_0.
$
Then for every $t\ne0$ with $|t|B_0\le1/8$, we obtain
\begin{equation}\label{eq:speed-stability}
 \frac{
 |\Capa(L_{t,\psi})-\Capa(L_{t,\widetilde\psi})|
 }{|t|}
 \le
 A_{n,s}\Capa(K)
 \|\psi-\widetilde\psi\|_\infty,
\end{equation}
where $A_{n,s}$ depends only on $n,s$.
\end{lemma}

\begin{proof}
Set \(p=n-2s\). We first prove \eqref{eq:speed-stability}.
Let \(\delta=\|\psi-\widetilde\psi\|_\infty\) and
\(\alpha=2|t|\delta\). Since \(|t|B_0\le 1/8\), we have
\(\alpha\le 1/2\) and, for every \(u\in\Sphere\), there is
\[
 \frac{1+t\psi(u)}{1+t\widetilde\psi(u)}
 \le 1+\frac{|t|\delta}{1-|t|B_0}
 \le 1+\alpha.
\]
Comparison of radial functions gives
\[
 L_{t,\psi}\subset(1+\alpha)L_{t,\widetilde\psi},
 \qquad
 L_{t,\widetilde\psi}\subset(9/8)K.
\]
By the monotonicity and homogeneity of Riesz capacity, we find
\[
 \Capa(L_{t,\psi})-\Capa(L_{t,\widetilde\psi})
 \le \bigl((1+\alpha)^p-1\bigr)(9/8)^p\Capa(K)
 \le A_{n,s}|t|\delta\,\Capa(K),
\]
where the last inequality follows from the mean value theorem
on \([1,3/2]\). Interchanging \(\psi\) and \(\widetilde\psi\)
proves \eqref{eq:speed-stability}.

Now let \(\psi\in C^\infty(\Sphere)\). Choose
\(\chi\in C_c^\infty((0,\infty))\) equal to one on the range
of \(\varrho_K\), and set
\[
 \varphi(x)=\chi(|x|)\psi(x/|x|)\quad {\rm for} \ x\ne0,
 \qquad \varphi(0)=0.
\]
Then \(\varphi\in C_c^\infty(\R^n)\). On each ray, the map
\(F_t(x)=(1+t\varphi(x))x\) sends \(ru\) to
\(r(1+t\chi(r)\psi(u))u\). For sufficiently small \(|t|\),
the radial coordinate is strictly increasing, since its derivative
is \(1+t\psi(u)(\chi(r)+r\chi'(r))\), uniformly close to one.
Thus \(F_t\) sends the radial interval of \(K\) in direction \(u\)
onto the interval with endpoint \(\varrho_K(u)(1+t\psi(u))u\).
Hence \(F_tK=L_{t,\psi}\). Proposition~\ref{prop:radial} and the
definition of \(\widetilde\Lambda_K\) give
\[
 \left.\frac{d}{dt}\Capa(L_{t,\psi})\right|_{t=0}
 =\int_{\partial K}\varphi\,d\Lambda_K
 =\int_{\Sphere}\psi\,d\widetilde\Lambda_K.
\]

Now let \(\psi\in C(\Sphere)\) and choose smooth
\(\psi_j\to\psi\) uniformly. Since these functions have a common
uniform bound, \eqref{eq:speed-stability} applies for all
sufficiently small \(|t|\), independently of \(j\). Using the
formula for \(\psi_j\), we obtain
\[
 \limsup_{t\to0}
 \left|
 \frac{\Capa(L_{t,\psi})-\Capa(K)}{t}
 -\int_{\Sphere}\psi\,d\widetilde\Lambda_K
 \right|
 \le
 \bigl(A_{n,s}\Capa(K)+\widetilde\Lambda_K(\Sphere)\bigr)
 \|\psi-\psi_j\|_\infty.
\]
Letting \(j\to\infty\) proves \eqref{eq:fixed-radial-derivative}.
\end{proof}

Applying Lemma \ref{lem:fixed-radial}, we have the following lemma.

\begin{lemma}
\label{lem:envelopes}
Let $K\in\Ko$, and let $g_t\in C(\Sphere)$ for $t>0$,
with $\|g_t\|_\infty\le B_0$. Suppose that there exist a function $g$ on $\Sphere$
and a $\widetilde\Lambda_K$-null set $N$ such that,
for every $u\in\Sphere\setminus N$ and every sequence
$t_j\rightarrow0^+$, $u_j\to u$,
\begin{equation}\label{eq:joint-convergence}
 g_{t_j}(u_j)\longrightarrow g(u).
\end{equation}
After changing $g$ on $N$, it is a bounded Borel
function, and
\begin{equation}\label{eq:moving-radial-derivative}
 \lim_{t\rightarrow0^+}
 \frac{\Capa(L_{t,g_t})-\Capa(K)}{t}
 =
 \int_{\Sphere}g\,d\widetilde\Lambda_K.
\end{equation}
\end{lemma}

\begin{proof}
Let \(d\) denote the spherical distance. For \(m\ge1\), define
\begin{equation}\label{eq:envelope-definition}
 \begin{aligned}
 A_m(u)
 &=\sup_{\substack{0<\tau<1/m\\v\in\Sphere}}
   \bigl(g_\tau(v)-m d(u,v)\bigr),\\
 B_m(u)
 &=\inf_{\substack{0<\tau<1/m\\v\in\Sphere}}
   \bigl(g_\tau(v)+m d(u,v)\bigr).
 \end{aligned}
\end{equation}
Both functions are \(m\)-Lipschitz. Taking \(v=u\) and using
\(\|g_t\|_\infty\le B_0\), we obtain
\begin{equation}\label{eq:eventual-squeeze}
 -B_0\le B_m(u)\le g_t(u)\le A_m(u)\le B_0,
 \qquad {\rm for}\  u\in\Sphere,\ 0<t<1/m.
\end{equation}
Also, \(A_m\) decreases and \(B_m\) increases with \(m\).

We show that \(A_m(u),B_m(u)\to g(u)\) for \(u\notin N\).
Fix such a point \(u\). Choose \(0<\tau_m<1/m\) and
\(v_m\in\Sphere\) such that
\[
 A_m(u)\le g_{\tau_m}(v_m)-m d(u,v_m)+1/m.
\]
Since \(A_m(u)\ge-B_0\), this gives
\[
 m d(u,v_m)\le 2B_0+1/m.
\]
Thus \(v_m\to u\), and \eqref{eq:joint-convergence} yields
\(g_{\tau_m}(v_m)\to g(u)\). It follows that
\(\limsup_m A_m(u)\le g(u)\). The reverse bound follows from
\(A_m(u)\ge g_{1/(2m)}(u)\). Applying the same argument to
\(-g_t\) gives \(B_m(u)\to g(u)\). In particular,
\(\lim_m A_m\) is a bounded Borel representative of \(g\).

Set
\[
 D_t=\frac{\Capa(L_{t,g_t})-\Capa(K)}{t}.
\]
For fixed \(m\) and all sufficiently small \(t>0\), applying \eqref{eq:eventual-squeeze}, we have
\[
 L_{t,B_m}\subset L_{t,g_t}\subset L_{t,A_m}.
\]
By the monotonicity of Riesz capacity and Lemma~\ref{lem:fixed-radial}, we obtain
\[
 \int_{\Sphere} B_m\,d\widetilde\Lambda_K
 \le \liminf_{t\rightarrow0^+}D_t
 \le \limsup_{t\rightarrow0^+}D_t
 \le \int_{\Sphere} A_m\,d\widetilde\Lambda_K.
\]
Letting \(m\to\infty\) and
applying  the dominated convergence theorem proves
\eqref{eq:moving-radial-derivative}.
\end{proof}

Based on the preceding results, we now obtain the variational formula for Riesz capacity under Minkowski sum.

 \begin{theorem}
\label{thm:wulff-variation}
Let $K\in\Ko$ and
$f\in C(\Sphere)$.
For sufficiently small $|t|$, set
\[
 h_t=h_K+tf+o(t,\cdot),
 \qquad
 K_t=[h_t],
\]
where $o(t,\cdot)/t\to 0$ uniformly on $\Sphere$, as $t\to 0$. 
Then the map $t\mapsto\Capa(K_t)$ is differentiable
at $t=0$, and
\[
 \left.\frac{d}{dt}\Capa(K_t)\right|_{t=0}
 =
 \int_{\Sphere}f(v)\,d\CM{K}{v}.
\]
\end{theorem}

\begin{proof}
Since $f$ is continuous, there exist positive constants $c$ and $\delta$ so that 
\[
\Big|f(u)+\frac{o(t,u)}{t}\Big|\le ch_{K}(u)
\]
for all $u\in \Sphere$ and $t\in (-\delta,\delta)$.
Then
\[
 (1-c|t|)K\subset K_t\subset(1+c|t|)K.\] 
  By the definition of the radial function, we get 
  $(1-c|t|)\varrho_K(u)\le \varrho_{K_{t}}(u)\le (1+c|t|)\varrho_{K}(u)$ for all $u\in \Sphere$. Let $g_t=\frac{\varrho_{K_{t}}(u)-\varrho(u)}{t\varrho(u)}$.
Since \(\varrho_{K_{t}}\to\varrho\) uniformly,
  we have 
\begin{equation}\label{eq:gt-bound}
 g_t
 \in C(\Sphere),\qquad \|g_t\|_\infty\le c.
\end{equation}

By the definition of the Wulff shape,  we have
 \begin{equation}\label{eq:radial-minimum}
 \varrho_{K_{t}}(u)
 =\min_{u\cdot v>0}\left\{\frac{h_t(v)}{u\cdot v},
 v\in\Sphere \right \}.
\end{equation} 
  
 Let
\[
 \tilde{r}_K:=\min_{v\in S^{n-1}} h_K(v),
 \qquad
 \tilde{R}_K:=\max_{v\in S^{n-1}} h_K(v).
\]
Note that the choice \(v=u\) gives  \( \varrho_{K_{t}}(u)\le (1+c|t|)\tilde{R}_{K}\). Then the minimum in \eqref{eq:radial-minimum} can be taken over
the compact set \(\{v\in\Sphere:u\cdot v\ge [(1-c|t|)\tilde{r}_{K}]/[(1+c|t|)\tilde{R}_{K}]\}\).  
Choose any minimizer \(v_t(u)\), 
then
\begin{equation}\label{eq:denominator}
 u\cdot v_t(u)\ge [(1-c|t|)\tilde{r}_{K}]/[(1+c|t|)\tilde{R}_{K}].
\end{equation}

At \(t=0\), the minimizing identity says that \(v_0(u)\) is an outer unit normal to \(K\) at \(x=\varrho_{K}(u)u\). In particular, set $\omega_K=\{u\in\mathbb S^{n-1}:\varrho_K(u)u\in\sigma_K\}$, when \(u\notin\omega_K\), \begin{equation}\label{eq:contact}  v_0(u)=\nu_K(x),\qquad h_K(\nu_K(x))=x\cdot\nu_K(x). 
\end{equation}
Moreover, for \(t>0\), we obtain
\begin{equation}\label{eq:speed-squeeze}
\frac{f(v_t(u))+o(t,v_t(u))/t}{\varrho(u)\,u\cdot v_t(u)}
\le g_t(u)\le
\frac{f(v_0(u))+o(t,v_0(u))/t}{\varrho(u)\,u\cdot v_0(u)}.
\end{equation}

Fix \(u\notin\omega_K\), let \(t_j\to0^+\) and \(u_j\to u\),
and put \(x=\varrho(u)u\). Every subsequential limit \(v\) of
either \(v_{t_j}(u_j)\) or \(v_0(u_j)\) satisfies
$ h_K(v)=x\cdot v.$
This follows by passing to the limit in the minimizing identity
\[
h_K(v_t(u_j))+tf(v_t(u_j))+o(t,v_t(u_j))
=\varrho_t(u_j)\,u_j\cdot v_t(u_j),
\]
with \(t=t_j\) or \(t=0\), due to uniform convergence of
\(\varrho_t\) and continuity of \(\varrho\). Since \(K\) has a
unique unit normal at \(x\), then \eqref{eq:speed-squeeze} gives
\begin{equation}\label{eq:wulff-joint}
 g_{t_j}(u_j)\longrightarrow
 g(u):=\frac{f(\nu_K(x))}{x\cdot\nu_K(x)}
      =\frac{f(\alpha_K(u))}{h_K(\alpha_K(u))}.
\end{equation}

By Proposition~\ref{prop:radial-density},
\(\widetilde\Lambda_K(\omega_K)=\Lambda_K(\sigma_K)=0\).
Since \(K_t=L_{t,g_t}\), Lemma~\ref{lem:envelopes} and
\eqref{eq:gt-bound}--\eqref{eq:wulff-joint} yield
\[
 \lim_{t\to0^+}\frac{\Capa(K_t)-\Capa(K)}{t}
 =\int_{\Sphere}g\,d\widetilde\Lambda_K.
\]

By \eqref{eq:smooth-Lambda} and \eqref{eq:boundary-measure},  for every Borel set \(\eta\subset\Sphere\), we have
\begin{equation}\label{eq:mu-radial-definition}
 \CM{K}{\eta}
 =\int_{\partial K\setminus\sigma_K}
   \frac{\ind_\eta(\nu_K(x))}{x\cdot\nu_K(x)}\,d\Lambda_K(x).
\end{equation}
Thus, by the definition of
\(\widetilde\Lambda_K\), we obtain
\[
 \begin{aligned}
 \int_{\Sphere}g\,d\widetilde\Lambda_K
 &=\int_{\partial K\setminus\sigma_K}
   \frac{f(\nu_K(x))}{x\cdot\nu_K(x)}\,d\Lambda_K(x)\\
 &=\int_{\Sphere}f(v)\,d\CM{K}{v}
 =\gamma_{n,s}\int_{\partial K}
   f(\nu_K(x))q_K(x)^2\,d\mathcal{H}^{n-1}(x).
 \end{aligned}
\]
This proves the right derivative at $t=0$. 
For $t>0$, we have $h_{-t}=h_K+t(-f)+o(-t,\cdot)$, where
$o(-t,\cdot)/t\to0$ uniformly. Applying the right-derivative formula
to $K_{-t}$ with direction $-f$ gives
\[
\lim_{t\to0^+}\frac{C_s(K_{-t})-C_s(K)}{-t}
=\int_{\mathbb S^{n-1}} f(v)\,dR_s(K,v).
\]
Thus the left and right derivatives hold.
\end{proof}

Following  \cite{HLYZ2016},
we next establish the first variation of Riesz capacity with respect to log-Minkowski sum. For $K\in\Ko$, define
\begin{equation}\label{eq:weighted-capacity-measure}
 d\mathcal G_s(K,v)=\frac{h_K(v)}{n-2s}\,d\CM{K}{v}.
\end{equation}

\begin{theorem}
\label{thm:log-wulff-variation}
Let $h\in\Cp$ and $K=[h]$.
Suppose that $h_t\in\Cp$ is defined for $|t|<t_0$,
that $h_0=h$, and that there exists $g\in C(\Sphere)$
such that
\[
 \left\|
 \frac{\log h_t-\log h}{t}-g
 \right\|_\infty
 \longrightarrow0 \quad {\rm as} 
\ t\to0.
\]
Then $ \mathcal G_s(K,\Sphere)=\Capa(K)$. The map $t\mapsto\Capa([h_t])$ is differentiable
at $t=0$, and
\begin{equation}\label{eq:log-variation}
 \begin{aligned}
 \left.\frac{d}{dt}\Capa([h_t])\right|_{t=0}
 &= (n-2s)\int_{\Sphere}g(v)\,d\mathcal G_s(K,v).
 \end{aligned}
\end{equation}
\end{theorem}

\begin{proof}It is clear that  \[h_{t}=h+tgh+o(t,\cdot).\] The conclusion follows immediately from Theorem \ref{thm:wulff-variation}.
\end{proof}

Next, we give some properties on the capacitary Riesz measures.

\begin{proposition}\label{prop:covariance}
For  $K\in \mathcal{K}^n$,  
$\CM{K}{\cdot}$ satisfies
\begin{equation}\label{eq:covariance}
 \begin{aligned}
 &\CM{K+a}{\cdot}=\CM{K}{\cdot}, \
 &\CM{rK}{\cdot}=r^{n-2s-1}\CM{K}{\cdot}, \ {\rm for} \ a \in \mathbb{R}^n, \ r>0.
 \end{aligned}
\end{equation}
Moreover,
\begin{equation}\label{eq:moments}
 \int_{\Sphere} h_K(u)\,d\CM{K}{u}=(n-2s)\Capa(K),\qquad \int_{\Sphere} u\,d\CM{K}{u}=0.
\end{equation}
\end{proposition}

\begin{proof}
For $a\in\mathbb{R}^n$ and $r>0$, let $T(x)=a+rx$. 
Then $C_s(TK)=r^{n-2s}C_s(K)$ and $v_{TK}(Tx)=v_K(x)$.
At $\mathcal{H}^{n-1}$-almost every $x\in\partial K$, the outer unit
normal is preserved by $T$. Since
\[
Tx+t\nu_K(x)=T\bigl(x+(t/r)\nu_K(x)\bigr),
\]
we have
$q_{TK}(Tx)
 =r^{-s}q_K(x)$.
Thus, by \eqref{eq:boundary-measure}, for every Borel set \(\eta\subset\Sphere\), we have
\[
 \CM{TK}{\eta}
 =\gamma_{n,s}r^{n-1-2s}
   \int_{\partial K}\ind_\eta(\nu_K(x))q_K(x)^2\,d\mathcal{H}^{n-1}(x)
 =r^{n-2s-1}\CM{K}{\eta}.
\]
This proves \eqref{eq:covariance}.

By translation invariance of $\mathcal{C}_s$ and $R_s$, we may assume  $K\in \mathcal{K}_o^n$.
Set $K_{t}=(1+t)K$, then \(\Capa((1+t)K)=(1+t)^{n-2s}\Capa(K)\). By
Theorem~\ref{thm:wulff-variation}, we obtain
\begin{equation}\label{choose Kt=(1+t)K}
 \int_{\Sphere}h_{K}(u) d\CM{K}{u}
 =(n-2s)\Capa(K).
\end{equation} For each \(u\in \Sphere\), choose \(\lambda_0>0\) sufficiently small that $K+\lambda_0 u\in \mathcal{K}_o^n$.
By   $\eqref{choose Kt=(1+t)K}$, we obtain
\begin{equation*}
\begin{aligned}
\mathcal{C}_s(K)=\mathcal{C}_s(K+\lambda_0 u)
&=\frac{1}{n-2s}\int_{\mathbb{S}^{n-1}} h_{K+\lambda_0 u}(v)\,dR_s(K+\lambda_0 u,v)\\
&=\frac{1}{n-2s}\int_{\mathbb{S}^{n-1}}\big(h_K(v)+\lambda_0\,u\cdot v\big)\,dR_s(K,v)\\
&=\mathcal{C}_s(K)
+\frac{\lambda_0}{n-2s}\int_{\mathbb{S}^{n-1}} u\cdot v\,dR_s(K,v).
\end{aligned}
\end{equation*}
So we get
\[0=\frac{\lambda_0}{n-2s}\int_{\mathbb{S}^{n-1}} u\cdot v\,dR_s(K,v).
\]
Since $u\in \Sphere$  
is arbitrary and $\lambda_0>0$, we have
\[
\int_{\mathbb{S}^{n-1}} v\,dR_s(K,v)=0.
\]
\end{proof}

\begin{proposition}\label{prop:nondegenerate-measure}
For every convex body $K$,  $\CM{K}{\cdot}$
is not concentrated on any great subsphere.
\end{proposition}

\begin{proof}
Suppose that, for some $e\in\Sphere$, 
$\CM{K}{\cdot}$ is concentrated on $e^\perp\cap\Sphere$.
By \eqref{eq:boundary-measure},
\[
 0
 =\CM{K}{\{u\in\Sphere:u\cdot e\ne0\}}
 =\gamma_{n,s}
 \int_{\substack{x\in\partial K\setminus\sigma_K\\
                 \nu_K(x)\cdot e\ne0}}
 q_K(x)^2\,d\mathcal{H}^{n-1}(x).
\]
Since $q_K>0$ for $\mathcal{H}^{n-1}$-almost every boundary point,
it follows that
\[
 \nu_K(x)\cdot e=0
 \qquad\text{for }\mathcal{H}^{n-1}\text{-almost every }x\in\partial K.
\]

Consider 
\[
 F(x)=(x\cdot e)e.
\]
Since $|e|=1$, we have $\operatorname{div}F=1$.
The interior of a convex body is a bounded Lipschitz domain,
so the divergence theorem gives
\[
 \begin{aligned}
 V(K)
 &=\int_{\Int K}\operatorname{div}F(x)\,dx\\
 &=\int_{\partial K}
      (x\cdot e)(\nu_K(x)\cdot e)\,d\mathcal{H}^{n-1}(x)\\
 &=0.
 \end{aligned}
\]
This contradicts $V(K)>0$.
\end{proof}

\begin{proposition}\label{eq:weak-continuity}
Let \(K_j\) and \(K\) be convex bodies in \(\R^n\). If \(K_j\to K\)
in Hausdorff distance, then
\[
 \CM{K_j}{\cdot}\rightharpoonup\CM{K}{\cdot}
 \qquad\text{on }\Sphere.
\]
\end{proposition}
\begin{proof}
By translation invariance, we may assume that
$rB\subset K\subset RB$ and $rB\subset K_j\subset RB$
for some $0<r<R$ and all sufficiently large $j$.
Set $\mathcal X=\overline{B_R(0)}\times\Sphere$ and let
$\pi_1:\mathcal X\to\overline{B_R(0)}$ be the projection
defined by $\pi_1(x,u)=x$.
For $L=K$ or $L=K_j$, let
\[
 \Pi_L=(\operatorname{Id},\nu_L)_*\Lambda_L.
\]
This measure is well defined since $\Lambda_L(\sigma_L)=0$.
By construction, $(\pi_1)_*\Pi_L=\Lambda_L$ and
$x\cdot u=h_L(u)$ for $\Pi_L$-almost every $(x,u)$.

By Lemma~\ref{lem:radial-continuity},
$\Lambda_{K_j}\rightharpoonup\Lambda_K$.
Thus the measures $\Pi_{K_j}$ have uniformly bounded mass
on the compact space $\mathcal X$.
Let $\Pi$ be any subsequential weak limit.
Since $\pi_1$ is continuous, we have $ (\pi_1)_*\Pi=\Lambda_K.$
Moreover,
\[
 \int_{\mathcal X}|x\cdot u-h_K(u)|\,d\Pi_{K_j}(x,u)
 \le \|h_{K_j}-h_K\|_\infty\,\Pi_{K_j}(\mathcal X)
 \longrightarrow0.
\]
Since the integrand is continuous, it follows that
$x\cdot u=h_K(u)$ for $\Pi$-almost every $(x,u)$.
Since $(\pi_1)_*\Pi=\Lambda_K$ and
$\Lambda_K$ is concentrated on $\partial K\setminus\sigma_K$,
we have $x\in\partial K\setminus\sigma_K$ for
$\Pi$-almost every $(x,u)$.
By the uniqueness of the outer unit normal at such points,
we obtain $u=\nu_K(x)$ $\Pi$-almost everywhere.
Consequently, $ \Pi=(\operatorname{Id},\nu_K)_*\Lambda_K=\Pi_K.$
This identifies every subsequential weak limit and hence
$\Pi_{K_j}\rightharpoonup\Pi_K$.

By \eqref{eq:mu-radial-definition}, for every
$f\in C(\Sphere)$, we have
\[
 \int_{\Sphere}f(u)\,d\CM{L}{u}
 =
 \int_{\mathcal X}\frac{f(u)}{h_L(u)}\,d\Pi_L(x,u).
\]
Since $h_{K_j}\to h_K$ uniformly and $h_{K_j},h_K\ge r$,
we have $f/h_{K_j}\to f/h_K$ uniformly.
Combining the preceding identity with the weak convergence
of $\Pi_{K_j}$ yields
\[
 \int_{\Sphere}f(u)\,d\CM{K_j}{u}
 \longrightarrow
 \int_{\Sphere}f(u)\,d\CM{K}{u}.
\]
\end{proof}

\section{Existence and uniqueness of solutions} \label{sec:ex}
In this section, we aim to establish the existence and uniqueness of solutions to the Minkowski problem for Riesz capacity.
\subsection{Existence}
Fix $n\geq 2$ and $s\in(0,1)$. We first state the variational results for a functional $\mathscr F$ on convex bodies  under the additional assumptions specified below.

\begin{proposition}
\label{prop:abstract-representation}
Let $\mathscr F:\Ko\to(0,\infty)$ be monotone with respect
to inclusion and homogeneous of degree $m>0$.
Suppose that, for every $K\in\Ko$ and $f\in C(\Sphere)$,
\[
 L_K(f)
 =
 \left.\frac{d}{dt}
 \mathscr F([h_K+tf])\right|_{t=0}
\]
exists, and that $f\mapsto L_K(f)$ is linear. Then for every $K\in\Ko$, there is a unique finite positive
Borel measure $\mu_F(K,\cdot)$ on $\Sphere$ such that
\[
 L_K(f)
 =
 \int_{\Sphere}f(u)\,d\mu_F(K,u)
 \qquad {\rm for} \  f\in C(\Sphere).
\]
If $r>0$ and $rB\subset K$, then
\[
 |L_K(f)|
 \le
 \frac{m\mathscr F(K)}{r}\|f\|_\infty.
\]
Moreover, for a fixed $a>0$, we have
\begin{equation}\label{eq:abstract-mass-scaling}
 \int_{\Sphere}h_K(u)\,d\mu_F(K,u)
 =m\mathscr F(K),
 \qquad
 \mu_F(aK,\cdot)
 =a^{m-1}\mu_F(K,\cdot).
\end{equation}
In addition, if $\mathscr F(L+b)=\mathscr F(L)$ for every
$b\in\R^n$ and every $L\in\Ko$ such that $L+b\in\Ko$, then
\[
 \int_{\Sphere}u\,d\mu_F(K,u)=0 \quad
 {\rm for}\  K\in\Ko.
\]
\end{proposition}

\begin{proof}
Fix \(K\in\Ko\). If \(f\ge0\), then \(K\subset[h_K+tf]\) for
\(t>0\), so monotonicity gives \(L_K(f)\ge0\). Thus \(L_K\) is
a positive linear functional. Since \([h_K+th_K]=(1+t)K\) for
\(t\) near zero, by the homogeneity of $\mathscr F$, we have
\[
 L_K(h_K)=m\mathscr F(K).
\]
If \(rB\subset K\), then \(h_K\ge r\), and hence
\(|f|\le \|f\|_\infty h_K/r\). Moreover,
\[
 |L_K(f)|\le L_K(|f|)
 \le \frac{\|f\|_\infty}{r}L_K(h_K)
 =\frac{m\mathscr F(K)}{r}\|f\|_\infty.
\]
By the Riesz representation theorem, there is a unique finite
positive Borel measure \(\mu_F(K,\cdot)\) such that
\[
 L_K(f)=\int_{\Sphere}f(u)\,d\mu_F(K,u)
 \quad {\rm for} \  f\in C(\Sphere).
\]
Taking \(f=h_K\) gives the first identity in
\eqref{eq:abstract-mass-scaling}.

For \(a>0\), the identity
\[
 [h_{aK}+tf]=a[h_K+(t/a)f]
\]
and homogeneity give \(L_{aK}(f)=a^{m-1}L_K(f)\).
Uniqueness of the representing measure then gives
\(\mu_F(aK,\cdot)=a^{m-1}\mu_F(K,\cdot)\).

Assume that $\mathscr F$  is translation invariant. Fix
\(b\in\R^n\) and set \(\ell_b(u)=b\cdot u\). Since
\([h_K+t\ell_b]=K+tb\in\Ko\) for sufficiently small \(|t|\), we obtain
\[
 b\cdot\int_{\Sphere}u\,d\mu_F(K,u)
 =L_K(\ell_b)=0.
\]
Since this holds for every \(b\in\R^n\), we complete the proof. 
\end{proof}

\begin{proposition}
\label{prop:abstract-prescription}
Let $\mathscr F$ satisfy the assumptions of
Proposition~\ref{prop:abstract-representation}. Let $\mu$ be a nonzero finite positive Borel
measure on $\Sphere$, and define
\[
 H_\mu(L)
 =
 \int_{\Sphere}h_L(u)\,d\mu(u),
 \qquad L\in\Ko.
\]
Suppose that
\[
 \bar{M}
 =
 \sup\{\mathscr F(L):L\in\Ko,\ H_\mu(L)\le1\}
 <\infty
\]
and that this supremum is attained at $K\in\Ko$.
Then $H_\mu(K)=1$ and
\begin{equation}\label{eq:abstract-prescription}
 \mu_F(K,\cdot)=m \bar{M} \mu.
\end{equation}
If $m\ne1$, the convex body $K=(m \bar{M})^{-1/(m-1)}K$
satisfies $\mu_F(K,\cdot)=\mu$.
If $m=1$, then
\[
 \mu_F(aK,\cdot)= \bar{M}\mu
 \qquad\text{for every }a>0.
\]
\end{proposition}

\begin{proof}
For every \(L\in\Ko\), since
\(\min_{\Sphere}h_L>0\) and \(\mu\ne0\), we have \(H_\mu(L)>0\). Also,
\(H_\mu(L)^{-1}L\) satisfies the constraint with equality.
Thus by the homogeneity of $\mathscr F$,
\[
 \mathscr F(H_\mu(L)^{-1}L)= H_\mu(L)^{-m}\mathscr F(L)\le \bar{M}.
\]
By the assumption, taking \(L=K\) and using \(\mathscr F(K)= \bar{M}>0\) gives
\(H_\mu(K)\ge1\). Due to $H_\mu(K)\le1$,
then \(H_\mu(K)=1\).

Fix \(f\in C(\Sphere)\), 
 let \(K_t=[h_{K}+tf]\) for sufficiently small \(|t|\).
Since \(h_{K_t}\le h_{K}+tf\) and \(\mu\) is positive,
\[
 H_\mu(K_t)\le  H_\mu(K)+t\int_{\Sphere}f\,d\mu= 1+t\int_{\Sphere}f\,d\mu.
\]
The preceding bound therefore gives
\begin{equation}\label{FK}
 \mathscr F(K_t)\le  \bar{M}(1+t\int_{\Sphere}f\,d\mu)^m,
\end{equation}
with equality at \(t=0\). Since both sides of \eqref{FK} are differentiable at $t=0$,  we further obtain
\[
 \int_{\Sphere}f(u)\,d\mu_F(K,u)
 =L_{K}(f)
 =m \bar{M}\int_{\Sphere}f(u)\,d\mu(u).
\]
Since this equality holds for every \(f\in C(\Sphere)\), we prove
\eqref{eq:abstract-prescription}.

Applying \eqref{eq:abstract-mass-scaling}, there is
\[
 \mu_F(aK,\cdot)=a^{m-1}m \bar{M}\mu, \quad a>0.
\]
If \(m\ne1\), taking \(a=(m \bar{M})^{-1/(m-1)}\) gives the prescribed
measure \(\mu\). If \(m=1\), the right-hand side equals \( \bar{M}\mu\).
\end{proof}

We now apply Proposition~\ref{prop:abstract-prescription} to Riesz
capacity. 
Recall
\[
 H_\mu(E)=\int_{\Sphere}h_E(u)\,d\mu(u).
\]
 If
\(\mu\) satisfies \eqref{eq:admissibility}, then \(H_\mu\) is translation
invariant.  Every  non-singleton \(E\in\Kn\) contains,
after translation, a segment \([-ae,ae]\) for some \(a>0\) and
\(e\in\Sphere\). Since \(\mu\) is not concentrated on \(e^\perp\cap\Sphere\), one sees
\[
 H_\mu(E)\ge a\int_{\Sphere}|e\cdot u|\,d\mu(u)>0,
\]

For a convex body $E$, define
\begin{equation*}
 \Phi_\mu(E)
 =\frac{1}{n-2s}\log\Capa(E)-\log H_\mu(E).
\end{equation*}
Since $\Phi_\mu$ is homogeneous
of degree zero, maximizing $\Phi_\mu$ over all
convex bodies is equivalent to the constrained
maximization problem in \eqref{eq:extremal-definition}.

\begin{lemma}\label{lem:maximizer-equation}
Let $\mu$ be a nonzero finite
positive Borel measure on $\Sphere$ satisfying \eqref{not concentrated on any great} and 
\eqref{eq:admissibility}.
Suppose that the finite supremum $S_\mu$ in
\eqref{eq:extremal-definition} is attained at a convex body
$K$ with nonempty interior. Then
\[
 \CM{K}{\cdot}=\kappa\mu
\]
with $\kappa=(n-2s)S_\mu$.
\end{lemma}

\begin{proof}
Since $\Capa(K)$ and  $\CM{K}{\cdot}$ both are translation invariant,  we may assume that
\(K\in\Ko\). By the assumption, one sees
\[
 H_\mu(K)=1,\qquad \Capa(K)=S_\mu.
\]
For any \(L\in\Ko\) with \(H_\mu(L)\le1\), we have
\(H_\mu(L)>0\), and \(H_\mu(L)^{-1}L\) satisfies the equality
constraint. Thus
\[
 \Capa(L)
 =H_\mu(L)^{n-2s}\,\Capa\bigl(H_\mu(L)^{-1}L\bigr)
 \le H_\mu(L)^{n-2s} S_\mu
 \le S_\mu.
\]
So \(K\) also attains the supremum over
\(L\in\Ko\) with \(H_\mu(L)\le1\).

Recall that Riesz capacity is monotone and homogeneous of degree \((n-2s)\). Applying Theorem~\ref{thm:wulff-variation} and
Proposition~\ref{prop:abstract-prescription}, we obtain
\[
 \CM{K}{\cdot}=\kappa\mu,
\]
where $\kappa=(n-2s)S_\mu$.
\end{proof}

\begin{lemma}\label{lem:usc}
Suppose that $E_j$ and $E$
are nonempty compact subsets of $\R^n$, contained in a common
bounded set, and that $E_j\to E$ in Hausdorff distance.
Then
\[
 \limsup_{j\to\infty}\Capa(E_j)\le\Capa(E).
\]
\end{lemma}

\begin{proof}
Let \(Q\) be a closed ball containing \(E\) and all \(E_j\), and set
\(L=\limsup_{j\to\infty}\Capa(E_j)\). By monotonicity,
\(0\le L\le\Capa(Q)<\infty\). If \(L=0\), the conclusion is immediate.
Otherwise, pass to a subsequence such that \(\Capa(E_j)>0\) and
\(\Capa(E_j)\to L\).

Let \(\lambda_j\) be the equilibrium probability measure of \(E_j\).
By compactness of \(\Prob(Q)\), we may pass to a further subsequence
such that \(\lambda_j\rightharpoonup\lambda\in\Prob(Q)\). Since
\[
 \int_{Q}\operatorname{dist}(x,E)\,d\lambda_j(x)
 \le d_H(E_j,E)\longrightarrow0,
\]
weak convergence gives
\(\int_{Q}\operatorname{dist}(x,E)\,d\lambda(x)=0\).
Thus \(\lambda\in\Prob(E)\).

Now \(\lambda_j\otimes\lambda_j\rightharpoonup\lambda\otimes\lambda\)
on \(Q\times Q\). The Riesz kernel is nonnegative and lower
semicontinuous, with value \(+\infty\) on the diagonal. Hence 
\[
 \Energy(E)\le\Energy(\lambda)
 \le\liminf_{j\to\infty}\Energy(\lambda_j)
 =\lim_{j\to\infty}\frac{1}{\Capa(E_j)}
 =\frac1L.
\]
Taking reciprocals yields \(\Capa(E)\ge L\), completing the proof.
\end{proof}

For $a\in\R$, write $a_+=\max\{a,0\}$.
For every $e\in\Sphere$, from $\supp\mu\not\subset e^\perp\cap\Sphere$, we find
\[
 \int_{\Sphere}(e\cdot u)_+\,d\mu(u)
 =
 \frac12\int_{\Sphere}|e\cdot u|\,d\mu(u)
 >0.
\]
Since $\Sphere$ is compact, it follows that
\begin{equation}\label{eq:coercivity}
 m_\mu
 :=
 \min_{e\in\Sphere}
 \int_{\Sphere}(e\cdot u)_+\,d\mu(u)
 >0.
\end{equation}

Based on Lemma \ref{lem:usc}, we next prove that the supremum in \eqref{eq:extremal-definition}
is attained and that every maximizer has nonempty interior. 

\begin{lemma}
\label{lem:flat}
Let $\mu$ be a nonzero finite
positive Borel measure on $\Sphere$ satisfying \eqref{not concentrated on any great} and 
\eqref{eq:admissibility}.
The supremum $S_\mu$ in \eqref{eq:extremal-definition}
is finite, positive, and attained.
Moreover, every maximizer has nonempty interior.
\end{lemma}

\begin{proof}
 First allow all nonempty compact convex sets
in the constraint \(H_\mu(E)=1\), and denote the resulting
supremum by \(S\). By translation invariance, we may assume
that \(0\in E\). For \(x\in E\setminus\{0\}\), we have
\(h_E(u)\ge(x\cdot u)_+\), so \eqref{eq:coercivity} gives
\[
 1=H_\mu(E)\ge |x|m_\mu.
\]
Thus \(E\subset m_\mu^{-1}B\). Since the ball
\(\mu(\Sphere)^{-1}B\) satisfies the constraint, monotonicity
of Riesz capacity gives \(0<S<\infty\).

By Blaschke's selection theorem, a subsequence of a translated
maximizing sequence converges in Hausdorff distance to a
compact convex set \(E\). Uniform convergence of support functions
gives \(H_\mu(E)=1\), and Lemma~\ref{lem:usc} gives
\(\Capa(E)\ge S\). Hence \(\Capa(E)=S\).

Suppose that a maximizer \(E\) has empty interior. Then \(E\)
lies in an affine hyperplane with unit normal \(e\). Let
\(\lambda\) be its equilibrium probability measure and put
\(I=\Energy(\lambda)=1/S\). For every sufficiently small \(\varepsilon>0\), a grid in the hyperplane
partitions \(E\) into Borel sets \(E_1,\ldots,E_N\), each of diameter
at most \(\varepsilon\), with \(N\le C_E\varepsilon^{-(n-1)}\). By the Cauchy--Schwarz inequality, we obtain
\begin{equation}\label{eq:close-pairs}
 (\lambda\otimes\lambda)\{(x,y):|x-y|\le\varepsilon\}
 \ge \sum_{i=1}^{N}\lambda(E_i)^2
 \ge \frac1N
 \ge c_E\varepsilon^{n-1}.
\end{equation}

Set \(E_\varepsilon=E+[-\varepsilon,\varepsilon]e\), and let
\(\lambda_\varepsilon\) be the average of the translates of
\(\lambda\) by \(\varepsilon e\) and \(-\varepsilon e\).
Then \(\lambda_\varepsilon\in\Prob(E_\varepsilon)\). Since
\((x-y)\cdot e=0\) for \(x,y\in E\), its energy
\(I_\varepsilon=\Energy(\lambda_\varepsilon)\) satisfies
\begin{equation}\label{eq:thickening-energy}
 I-I_\varepsilon
 =\frac12\iint_{E\times E}
 \left(
 |x-y|^{-(n-2s)}-(|x-y|^2+4\varepsilon^2)^{-(n-2s)/2}
 \right)\,d\lambda(x)\,d\lambda(y).
\end{equation}
The integrand is nonnegative. For \(0<|x-y|\le\varepsilon\),
it is at least \((1-5^{-(n-2s)/2})\varepsilon^{-(n-2s)}\). The diagonal
has zero \(\lambda\otimes\lambda\) measure because \(I<\infty\).
It follows from \eqref{eq:close-pairs} that
\[
 I-I_\varepsilon\ge c_E\varepsilon^{n-1-(n-2s)}
 =c_E\varepsilon^{2s-1}.
\]
Since \(I_\varepsilon\le I\), then
\begin{equation}\label{eq:thickening-capacity}
 \Capa(E_\varepsilon)-\Capa(E)
 \ge \frac{I-I_\varepsilon}{I I_\varepsilon}
 \ge c'_E\varepsilon^{2s-1}.
\end{equation}

On the other hand, let \(b=\int_{\Sphere}|e\cdot u|\,d\mu(u)\).
Since \(h_{E_\varepsilon}(u)=h_E(u)+\varepsilon|e\cdot u|\),
we have \(H_\mu(E_\varepsilon)=1+b\varepsilon\). Rescaling
\(E_\varepsilon\) to satisfy the constraint and using maximality
of \(E\), we obtain
\[
 \Capa(E_\varepsilon)-\Capa(E)
 \le S\bigl((1+b\varepsilon)^{n-2s}-1\bigr)
 \le C_E\varepsilon.
\]
Together with \eqref{eq:thickening-capacity}, this implies
\(c'_E\varepsilon^{2s-2}\le C_E\); due to \(s<1\), this is a contradiction as
\(\varepsilon\downarrow0\).
Hence, every maximizer in the enlarged class has nonempty interior. In particular, its maximum is attained in the original class, so \(S=S_\mu\). 
\end{proof}

We are now ready to  prove Theorem \ref{thm:existence}.

\begin{proof}[Proof of Theorem~\ref{thm:existence}]
 If \(\CM{K}{\cdot}=\mu\), then
\eqref{eq:moments} gives \(\int_{\Sphere}u\,d\mu(u)=0\), and
Proposition~\ref{prop:nondegenerate-measure} shows that \(\mu\)
is not concentrated on any great subsphere. Thus \eqref{not concentrated on any great} and 
\eqref{eq:admissibility} are necessary.

Now assume  that \(\mu\) satisfies \eqref{not concentrated on any great} and \eqref{eq:admissibility}.
By Lemmas~\ref{lem:flat} and \ref{lem:maximizer-equation},
there is a convex body \(K\) such that
\[
 H_\mu(K)=1,\qquad \Capa(K)=S_\mu>0,\qquad
 \CM{K}{\cdot}=\kappa\mu,
\]
where $\kappa=(n-2s)S_\mu$. Set $p=n-2s$. By Proposition~\ref{prop:covariance}, 
if \(p\ne1\), let
\begin{equation}\label{eq:final-scale}
 r=(pS_\mu)^{-1/(p-1)},\qquad K_0=rK.
\end{equation}
We have
\[
 \CM{K_0}{\cdot}=r^{p-1}\CM{K}{\cdot}=\mu.
\]

If \(p=1\) and \(S_\mu=1\), then \(K\) itself is a solution.
It remains to prove that \(S_\mu=1\) is necessary when \(p=1\).
In this case, \(n=2\) and \(s=1/2\). Suppose
\(\CM{K_0}{\cdot}=\mu\), and translate \(K_0\) so that \(K_0\in\Ko\).
By  \cite[Theorem~1.1(ii)]{NR2015}, we obtain
\[
 \Capa(K_0+tK)\ge \Capa(K_0)+t\Capa(K) \qquad {\rm for}\  t\ge0.
\]
Since \(K_0+tK=[h_{K_0}+t h_{K}]\), taking the right derivative
at $t=0$ and applying Theorem~\ref{thm:wulff-variation} gives
\begin{align*}
 S_\mu=\Capa(K)&\le \lim_{t=0^{+}}\frac{\Capa(K_0+tK)-\Capa(K_0)}{t}\\
 =&\int_{\Sphere}h_{K}(u)\,d\CM{K_0}{u}=\int_{\Sphere}h_{K}(u)\,d\mu(u)
 =H_\mu(K)=1.
\end{align*}
On the other hand, \eqref{eq:moments} gives
\(H_\mu(K_0)=\Capa(K_0)>0\). Set \(\widehat K=H_\mu(K_0)^{-1}K_0\), then \(H_\mu(\widehat K)=1\). By the degree-one homogeneity of $\Capa$, we have \(\Capa(\widehat K)=1\). It follows from \eqref{eq:extremal-definition} that  \(S_\mu\ge1\). Hence
\(S_\mu=1\).
\end{proof}

\subsection{Uniqueness}
\label{subsec:low-order-uniqueness}

Let $n\ge2$, $0<s\le\tfrac12$, and
\[
p=n-2s\ge1,
\qquad
F_s(K)=\mathcal C_s(K)^{1/p}.
\]
By Clark--Laugesen \cite[Theorems~2 and~4]{ClarkLaugesen2026BM}, one sees that for convex bodies $K,L$ and $t \in [0,1]$, 
\begin{equation}\label{eq:low-order-bm}
F_s((1-t)K+tL)
\ge (1-t)F_s(K)+tF_s(L).
\end{equation}
 Equality holds if and
only if $L=rK+z$ for some $r>0$ and $z\in\mathbb R^n$.
We apply this inequality to prove uniqueness.

\begin{proposition}\label{prop:low-order-support}
For convex bodies $K,L$, we have
\begin{equation}\label{eq:low-order-support}
\frac1p\int_{S^{n-1}}h_L\,d\CM{K}{u}
\ge
\mathcal C_s(K)^{(p-1)/p}\mathcal C_s(L)^{1/p}.
\end{equation}
Equality holds if and only if $L=rK+z$ for some $r>0$ and
$z\in\mathbb R^n$.
\end{proposition}

\begin{proof}
By translation invariance, we may assume $0\in\operatorname{int}K$.
Set
\[
K_t=(1-t)K+tL,
\qquad
g(t)=F_s(K_t),
\qquad {\rm for} \  0\le t\le1.
\]
By Theorem \ref{thm:wulff-variation}, we obtain
\begin{align*}
g'(0^+)
&=\frac{\mathcal C_s(K)^{1/p-1}}{p}
  \int_{S^{n-1}}(h_L-h_K)\,d\CM{K}{u}\\
&=\frac{\displaystyle\int_{S^{n-1}}h_L\,d\CM{K}{u}}
  {p\,\mathcal C_s(K)^{(p-1)/p}}-F_s(K).
\end{align*}
Since $g$ is concave,
\[
g'(0^+)\ge g(1)-g(0)=F_s(L)-F_s(K),
\]
which proves \eqref{eq:low-order-support}.
If equality holds, then $g'(0^+)=g(1)-g(0)$ and
\[
(1-t)g(0)+tg(1)
\le g(t)
\le g(0)+tg'(0^+)
=(1-t)g(0)+tg(1).
\]
Thus equality holds in \eqref{eq:low-order-bm}, so $L=rK+z$.
Conversely, if $L=rK+z$, homogeneity and translation invariance give
 equality in
\eqref{eq:low-order-support}.
\end{proof}

We are now in a position to prove the uniqueness result.
\begin{proof}[Proof of Theorem \ref{thm:intro-rev-uniqueness}]
Recall $p=n-2s$. Put $A=\mathcal C_s(K)>0$ and $B=\mathcal C_s(L)>0$. Since $R_s(K,\cdot)=R_s(L,\cdot)$,
\[
\frac1p\int_{S^{n-1}}h_L\,dR_s(K)=B,
\qquad
\frac1p\int_{S^{n-1}}h_K\,dR_s(L)=A.
\]
Applying \eqref{eq:low-order-support}, we have
\[
B\ge A^{(p-1)/p}B^{1/p},
\qquad
A\ge B^{(p-1)/p}A^{1/p}.
\]
If $p>1$, these inequalities imply $A=B$, so equality holds in
\eqref{eq:low-order-support}. If $p=1$, equality holds there directly.
By Proposition~\ref{prop:low-order-support}, we have $L=rK+z$. This implies
\[
R_s(K,\cdot)
=R_s(L,\cdot)
=r^{p-1}R_s(K,\cdot).
\]
Since $R_s(K,\cdot)\ne0$, we obtain $r=1$ when $p>1$.
\end{proof}

\section{Regularity of solutions}
\label{sec:reg}

In this section, we fix $n\geq2$ and $0<s<1$. Let $K$ be a convex body satisfying
\begin{equation}\label{reg:prescription}
 \gamma_{n,s}\int_{\nu_K^{-1}(\eta)}q_K^2\,d\HH^{n-1}
       =\int_\eta f\,d\sigma,\qquad {\rm for} \ {\rm Borel} \ \eta\subset\Sphere.
\end{equation}

By translation and dilation, assume
\begin{equation}\label{reg:normalization}
 B\subset K\subset RB,\qquad R\geq1.
\end{equation}
It follows from \eqref{reg:normalization} that
\begin{equation*}
 \HH^{n-1}(\partial K\cap B_r(z))\asymp r^{n-1}
 \quad {\rm for}\  z\in\partial K,\ 0<r<r_0.
\end{equation*}
For each such $z,r$, choose an exterior corkscrew point $A_r(z)$ with
\[
 \dist(A_r(z),K)\asymp r,\qquad |A_r(z)-z|\leq Cr,
\]
where \(\asymp\) means that each side is bounded by a constant multiple of the other. Any two such points at distance at most $Cr$ are joined by a Harnack
chain of uniformly bounded length.

Recall that $v_K=1-U_K$, where $U_K$ is the capacitary potential of
$K$. In particular,
\begin{equation}\label{reg:VK-properties}
 v_K|_K=0,\qquad 0\leq v_K\leq1,\qquad
 \lim_{|y|\to\infty}v_K(y)=1,\qquad
 (-\Delta)^sv_K=0\quad\text{in }\R^n\setminus K.
\end{equation}

We first establish the following boundary estimates for capacitary potentials.
\begin{lemma}
\label{reg:ray}
Let $x\in\partial K$, and let $\nu$ be any outer unit
normal at $x$. If $e\in\Sphere$ and $e\cdot\nu\geq c_*>0$, then
\begin{equation}\label{reg:oblique-growth}
 v_K(x+te)\leq C(c_*)\left(\frac{t}{r}\right)^s
                 v_K(x+re),\qquad 0<r\leq t.
\end{equation}
For $e=\nu$, $v_K(x+t\nu)/t^s$ is nonincreasing
as $t$ increases. Its limit at zero exists in $(0,\infty]$.
\end{lemma}
\begin{proof}
Put $H^+=\{y:(y-x)\cdot\nu>0\}$. This half-space is contained in
$\R^n\setminus K$. The half-space Poisson representation for the
fractional Laplacian gives (see \cite{Bogdan1997})
\begin{equation}\label{reg:halfspace}
 \frac{v_K(x+te)}{t^s}
 =c_{n,s}(e\cdot\nu)^s
 \int_{H^-}\frac{v_K(z)}{(-(z-x)\cdot\nu)^s
                          |x+te-z|^n}\,dz,
\end{equation}
where $H^- =\{z:(z-x)\cdot\nu<0\}$ and $c_{n,s}>0$ is the
Poisson-kernel constant.  For $e=\nu$, the denominator in the integral
increases with $t$. Monotone convergence theorem therefore proves the
limit assertion, allowing an infinite limit at this stage.
For a general $e$ as in the lemma and $z\in H^-$,
\[
 |x+te-z|\geq t c_*,\qquad
 |x+re-z|\leq |x+te-z|+(t-r)
            \leq(1+c_*^{-1})|x+te-z|.
\]
Since $v_K\geq0$, \eqref{reg:halfspace} and the kernel comparison give
\begin{align*}
 \frac{v_K(x+te)}{t^s}
 &\leq (1+c_*^{-1})^n c_{n,s}(e\cdot\nu)^s
       \int_{H^-}\frac{v_K(z)}{(-(z-x)\cdot\nu)^s
                              |x+re-z|^n}\,dz\\
 &= (1+c_*^{-1})^n\frac{v_K(x+re)}{r^s}.
\end{align*}
Multiplying by $t^s$ on both sides proves \eqref{reg:oblique-growth}, with
$C(c_*)=(1+c_*^{-1})^n$. Positivity follows from the positivity of
$v_K$ in the exterior.
\end{proof}

\begin{lemma}\label{reg:local-square}
There is $r_0>0$ such that, for $z\in\partial K$ and $0<r<r_0$,
\begin{align}
 q_K(x)&\geq c r^{-s}v_K(A_r(z))
       &&\text{for a.e. }x\in\partial K\cap B_r(z),\label{reg:local-lower}\\
 \int_{\partial K\cap B_r(z)}q_K^2\,d\HH^{n-1}
       &\leq C r^{n-1-2s}v_K(A_r(z))^2.\label{reg:local-upper}
\end{align}
Consequently, $q_K$ is finite almost everywhere, with
\begin{equation}\label{reg:global-trace}
 \essinf_{\partial K}q_K\geq c>0,\qquad
 \int_{\partial K}q_K^2\,d\HH^{n-1}\leq C,
\end{equation}
and $q_K^2$ is an $A_1$ weight on $\partial K$, with controlled constant.
\end{lemma}
\begin{proof}
At a point $x$ with a unique normal, the point $x+r\nu_K(x)$ has
distance exactly $r$ from $K$. Lemma~\ref{reg:ray} and a Harnack
chain give
\[
 q_K(x)\geq r^{-s}v_K(x+r\nu_K(x))
             \geq c r^{-s}v_K(A_r(z)),
\]
proving \eqref{reg:local-lower}.

For the upper bound, let $\nu$ be any outer unit normal at $z$
and put $A=z+r\nu$. Set $b=(2R)^{-1}$, so that
$bB\subset b K\subset B$. For $r_0$ small enough that
$b r_0\le\ell_*$, apply Lemma~\ref{lem:upper} to $b K$
at $b z$ with radius $b r$. Since
$q_{b K}(b x)=b^{-s}q_K(x)$ and
$v_{b K}(b A)=v_K(A)$,  we have
\[
 \frac{1}{\HH^{n-1}(\partial K\cap B_r(z))}
 \int_{\partial K\cap B_r(z)} q_K^2\,d\HH^{n-1}
 \le C r^{-2s}v_K(A)^2
 \le C r^{-2s}v_K(A_r(z))^2.
\]
The last inequality follows from a Harnack chain joining $A$ to
$A_r(z)$. Since $\HH^{n-1}(\partial K\cap B_r(z))\asymp r^{n-1}$,
this proves \eqref{reg:local-upper}.

The upper bound in \eqref{reg:global-trace} follows by a finite
covering. For the lower bound, monotonicity of equilibrium
potentials and $K\subset RB$ imply $v_K\geq v_{RB}$. Choose
$T=T(n,s,R)$ so large that $v_{RB}\geq1/2$ whenever
$|y|\geq T-R$. Then
\[
 q_K(x)\geq T^{-s}v_K(x+T\nu_K(x))\geq\tfrac12 T^{-s}.
\]
For every small boundary ball $\partial K\cap B_r(z)$, we have
\[
 \frac1{\HH^{n-1}(\partial K\cap B_r(z))}
 \int_{\partial K\cap B_r(z)}q_K^2\,d\HH^{n-1}
 \leq C\left(\essinf_{\partial K\cap B_r(z)}q_K\right)^2.
\]
For larger balls, the same bound follows from \eqref{reg:global-trace}.
Thus $q_K^2\in A_1(\partial K)$.

\end{proof}

For a bounded open convex set $E$ in an $(n-1)$-dimensional affine
space, define its normalized distance by
\begin{equation}\label{reg:delta}
 \delta_E(y)=\inf\left\{\frac{|y-y^-|}{|y-y^+|}:
       y^-,y^+\in\partial E,\ y\in(y^-,y^+)\right\}.
\end{equation}
Including both chord orientations gives $0<\delta_E\leq1$;
$\delta_E$ is invariant under nonsingular affine maps.
If $y_0$ is the center of a John ellipsoid of $E$ and
$y=(1-t)w+ty_0$, $w\in\partial E$, $0<t\leq1$, then
\begin{equation}\label{reg:delta-radial}
 c_{n-1}t\leq\delta_E(y)\leq C_{n-1}t.
\end{equation}
Indeed, in John coordinates,
\[
 B\subset E-y_0\subset(n-1)B,\qquad
 B_t(y)=(1-t)w+tB(y_0,1)\subset E,
\]
so $\dist(y,\partial E)\geq t$ and $\diam E\leq2(n-1)$. Every
chord through $y$ therefore has both endpoint distances at least $t$
and at most $2(n-1)$, giving $\delta_E(y)\geq c_{n-1}t$. The chord
through $w,y_0$, extended to the opposite boundary point, gives
$\delta_E(y)\leq C_{n-1}t$.

Fix $\theta\in\Sphere$ and a plane
$\Pi=\{x:x\cdot\theta=b\}$ with $b\geq1/2$. Suppose the cap
\[
 F=\partial K\cap\{x:x\cdot\theta>b\}
\]
is nonempty. Let $E=\Int_\Pi(K\cap\Pi)$, and let $a$ be its
inradius. Radial projection and its inverse are denoted by
\begin{equation}\label{reg:cap-projection}
 P(x)=\frac{b x}{x\cdot\theta},\qquad T=P^{-1}:E\longrightarrow F,
 \qquad \delta_F(x)=\delta_E(Px).
\end{equation}
Since $x\cdot\theta\geq b\geq1/2$ and $B\subset K\subset RB$,
\[
 \|DP\|+\operatorname{Lip}(T)\leq C_R,
 \qquad \HH^{n-1}(F)\asymp\HH^{n-1}(E).
\]
For $y\in E$, $T(y)=\varrho_K(y/|y|)y/|y|$; the bounds
$B\subset K\subset RB$ and $|y|\geq b\geq1/2$ give the stated Lipschitz bound. 

We then study a weighted estimate on convex cap.
\begin{lemma}\label{reg:D}
Let $M_F=\essinf_F q_K$. For every fixed
$c_1>0$, we obtain
\begin{equation}\label{reg:D-eq}
 \frac{1}{\HH^{n-1}(\partial K\cap B_{c_1a}(x))}
       \int_{\partial K\cap B_{c_1a}(x)}q_K^2\,d\HH^{n-1}
       \leq C\delta_F(x)^{-2s}M_F^2,\qquad x\in F.
\end{equation}
The constant depends only on $n,s,R,c_1$.
\end{lemma}
\begin{proof}
Assume first that $a<a_*$, where $a_*=a_*(n,s,R,c_1)>0$ is small
enough. The case $a\geq a_*$ is treated at the end.
Set $d=\max_{z\in K}(z\cdot\theta-b)$ and choose
$z_*\in K$ with $z_*\cdot\theta=b+d$. The convex hull of $z_*$ and
$B_{1/2}\cap\theta^\perp$ lies in $K$; its section at height $b$
contains a disk of radius $d/[2(b+d)]$. Since $b+d\leq R$,
\begin{equation}\label{reg:height}
 a\geq\frac{d}{2(b+d)}\geq\frac{d}{2R},\qquad d\leq2Ra.
\end{equation}
For $y\in E$, write $T(y)=\lambda(y)y$. Then
\[
 1\leq\lambda(y)\leq1+d/b,\qquad
 |T(y)-y|\leq |y|d/b\leq4R^2a.
\]
Fix $L_0\geq8R$ and set $Z(y)=(1+L_0a)y$. Since $y\cdot\theta=b$,
\[
 Z(y)\cdot\theta-\max_{z\in K}z\cdot\theta
 =L_0ab-d\geq(L_0/2-2R)a\geq2Ra.
\]
As $y\in K$ and $|y|\leq R$, this gives
\begin{equation}\label{reg:Z-geometry}
 ca\leq\dist(Z(y),K)\leq Ca,\qquad |Z(y)-T(y)|\leq Ca.
\end{equation}

Let $y_0$ be the John center. In John coordinates, for each $y\in E$, there are $w\in\partial E$ and $t\in[c_{n-1},1]$ such that
\[
 y_0=(1-t)w+ty,\qquad \Phi(z)=w+t(z-w),\qquad \Phi(K)\subset K.
\]
Indeed, for $y\ne y_0$, write $y-y_0=\rho_+v$ and
$w-y_0=-\rho_-v$. In John coordinates,
$1\leq\rho_-\leq n-1$ and $\rho_+\leq n-1$, and the identity
$y_0=(1-t)w+ty$ gives
\[
 t=\frac{\rho_-}{\rho_-+\rho_+}\geq\frac1n.
\]
For $y=y_0$, take $t=1$, then
\begin{equation}\label{reg:contraction}
 v_K(z)\leq v_{\Phi(K)}(z)=v_K(\Phi^{-1}z).
\end{equation}
Since $\Phi(y)=y_0$,
\[
 \Phi^{-1}Z(y_0)=y+\frac{L_0a}{t}y_0,\qquad
 |\Phi^{-1}Z(y_0)-Z(y)|\leq Ca.
\]
Both points lie above the support plane $z\cdot\theta=b+d$ by at
least $L_0ab-d\geq ca$. The joining segment has length at most
$Ca$, so a bounded number of Harnack balls in this exterior half-space
gives $v_K(Z(y_0))\leq C v_K(Z(y))$. For almost every $y$, apply
\eqref{reg:local-lower} at $T(y)$ with radius $a$ and compare the
corkscrew point with $Z(y)$ by the previous Harnack-chain estimate:
\[
 v_K(Z(y))\leq C v_K(A_a(T(y)))\leq C a^s q_K(T(y)).
\]
Since $T$ is bi-Lipschitz, taking the essential infimum gives
\begin{equation}\label{reg:center-value}
 v_K(Z(y_0))\leq C a^s M_F.
\end{equation}

For arbitrary $y\in E$, choose $w\in\partial E$ and $t\asymp\delta_E(y)$
so that
\[
 y=(1-t)w+ty_0,\qquad \Phi(z)=w+t(z-w),\qquad \Phi(y_0)=y.
\]
Then
\[
 \Phi^{-1}Z(y)=y_0+(L_0a/t)y.
\]
Write $Z_t=(1+L_0a/t)y_0$,
\[
 |\Phi^{-1}Z(y)-Z_t|=\frac{L_0a}{t}|y-y_0|\leq Ca/t.
\]
Both points lie at height $b+L_0ab/t$. Thus every point $z$ of the
joining segment satisfies
\[
 z\cdot\theta-\max_{x\in K}x\cdot\theta
 =\frac{L_0ab}{t}-d\geq\frac{L_0a}{4t},
\]
with $b\geq1/2$, $d\leq2Ra$, $t\leq1$, and $L_0\geq8R$.
Consequently, a bounded number of Harnack balls of radius comparable
to $a/t$ covers the segment outside $K$. By
\eqref{reg:contraction}, we obtain
\begin{equation}\label{reg:offcenter}
 v_K(Z(y))\leq C v_K(Z_t).
\end{equation}
Write $x_0=T(y_0)=\lambda_0y_0$, $e_0=y_0/|y_0|$. Then
\[
 1\leq\lambda_0\leq1+d/b\leq1+4Ra,\qquad
 e_0\cdot\nu_0=\frac{h_K(\nu_0)}{|x_0|}\geq R^{-1}
\]
for every supporting normal $\nu_0$ at $x_0$. Put
\[
 r_0=|Z(y_0)-x_0|=(1+L_0a-\lambda_0)|y_0|,\qquad
 r_t=|Z_t-x_0|=(1+L_0a/t-\lambda_0)|y_0|.
\]
For $L_0\geq8R$, $r_t\geq r_0\asymp a$ and $r_t/r_0\leq C/t$.
Lemma~\ref{reg:ray} therefore gives
\[
 v_K(Z_t)\leq C(r_t/r_0)^s v_K(Z(y_0))
              \leq Ct^{-s}v_K(Z(y_0)).
\]
Combining with \eqref{reg:center-value} and \eqref{reg:offcenter},
we obtain
\begin{equation}\label{reg:cap-value}
 v_K(Z(y))\leq C\delta_E(y)^{-s}a^s M_F.
\end{equation}
Let $x=T(y)$. Applying \eqref{reg:local-upper} at radius $c_1a$ and
using the Harnack-chain comparison between $A_{c_1a}(x)$ and $Z(y)$,
which are both at distance comparable to $a$ from $K$ and within
$C(c_1,R)a$ of $x$, gives
\[
 \frac{\int_{\partial K\cap B_{c_1a}(x)}q_K^2\,d\HH^{n-1}}
      {\HH^{n-1}(\partial K\cap B_{c_1a}(x))}
 \leq Ca^{-2s}v_K(Z(y))^2
 \leq C\delta_E(y)^{-2s}M_F^2.
\]

If $a\geq a_*$, then $c_1a\geq c_1a_*$, applying \eqref{reg:global-trace}, we find
\[
 \frac{\displaystyle\int_{\partial K\cap B_{c_1a}(x)}q_K^2\,d\HH^{n-1}}
      {\HH^{n-1}(\partial K\cap B_{c_1a}(x))}\leq C,
 \qquad M_F\geq c>0,\qquad\delta_E(y)\leq1.
\]
This proves \eqref{reg:D-eq}.
\end{proof}

\begin{lemma}\label{reg:C}
For the above cap $F$, there is
\begin{equation}\label{reg:C-eq}
 \int_F\delta_F(x)^s q_K(x)^2\,d\HH^{n-1}(x)
      \leq C\HH^{n-1}(F)\,\essinf_F q_K^2.
\end{equation}
For a nonempty cap $\widetilde{F}=\partial K\cap\{x:x\cdot\theta>b\}$
with $b<1/2$, we have the stronger estimate
\begin{equation}\label{reg:large-cap}
 \int_{\widetilde{F}}q_K^2\,d\HH^{n-1}\leq C\HH^{n-1}(\widetilde{F})\,\essinf_{\widetilde{F}} q_K^2
\end{equation}
\end{lemma}
\begin{proof}
We use the following precise geometric content of
\cite[Lemma~6.16]{Jerison1996}. Choose orthogonal Euclidean
coordinates whose axes are parallel to the principal axes of a
John ellipsoid of $E$, and tile the affine space by cubes of side
$\ell<a$; retain those meeting $E$,
write $Q^*$ for a fixed concentric dilation, and set
$\delta_Q=\sup_{E\cap Q^*}\delta_E$. Then
\begin{equation}\label{reg:cube-lemma}
 \sum_{\delta_Q\leq u}|Q|\leq C_{n-1}u|E|,\qquad0<u\leq1.
\end{equation}
The sum uses full cube volumes $|Q|$, including the portions outside
$E$; the non-strict inequality follows from the strict version by
replacing $u$ with $u+\varepsilon$ and letting $\varepsilon\downarrow0$.

Take $\ell=c_0a$, where $c_0=c_0(n,R)>0$ is small enough that
$C_Rc_0<1$. The cubes cover $E$ with disjoint interiors. Apply
Lemma~\ref{reg:D} with $c_1=1$.
For each $Q$, choose $y_Q\in E\cap Q^*$ with
$\delta_E(y_Q)\geq\delta_Q/2$. For $z\in E\cap Q$,
\[
 |T(z)-T(y_Q)|\leq C_R|z-y_Q|\leq C_R\ell,
 \qquad \delta_F(T(z))=\delta_E(z)\leq\delta_Q.
\]
Thus $T(E\cap Q)\subset\partial K\cap B_{c_1a}(T(y_Q))$. Using
Lemma~\ref{reg:D}, we get
\[
 \int_{T(E\cap Q)}q_K^2\,d\HH^{n-1}\leq C a^{n-1}\delta_E(y_Q)^{-2s}M_F^2\leq C|Q|\delta_Q^{-2s}M_F^2.
\]
Here $|Q|\asymp\ell^{n-1}\asymp a^{n-1}$. Therefore
\begin{align*}
 \int_F\delta_F^s q_K^2\,d\HH^{n-1}
 &\leq C M_F^2\sum_Q |Q|\delta_Q^{-s}\\
 &\leq C M_F^2|E|\sum_{j=0}^{\infty}2^{(j+1)s}2^{-j}\\
 &\leq C_s M_F^2|E|.
\end{align*}
Since \eqref{reg:cube-lemma} gives
$\sum_{2^{-j-1}<\delta_Q\leq2^{-j}}|Q|\leq C2^{-j}|E|$,
\[
 \sum_{j=0}^{\infty}2^{(j+1)s}2^{-j}
       =\frac{2^s}{1-2^{s-1}}<\infty\quad\Longleftrightarrow\quad s<1.
\]
Since $\HH^{n-1}(F)\asymp|E|$ and
$M_F^2=\essinf_Fq_K^2$, this proves \eqref{reg:C-eq}.

If $b<1/2$, then $\rho_K(u)\geq1$ and
\[
 u\cdot\theta>3/4\quad\Longrightarrow\quad
 (\rho_K(u)u)\cdot\theta>3/4>b.
\]
For the radial map $r_K(u)=\rho_K(u)u$, there is
\[
 J_{n-1}r_K(u)=\frac{\rho_K(u)^{n-1}}
 {u\cdot\nu_K(r_K(u))}\geq1\quad\text{for a.e. }u\in\Sphere.
\]
Thus $\HH^{n-1}(\widetilde{F})\geq c_n$. Applying 
\eqref{reg:global-trace}, we have \eqref{reg:large-cap}.
\end{proof}

Let $\mathfrak g_K$ be the gauge of $K$:
\[
 \mathfrak g_K(z)=\inf\{t>0:z\in tK\}.
\]
For $e\in\Sphere$, identify $e^\perp$ with $\R^{n-1}$ and set
\begin{equation}\label{reg:gauge-chart}
 w(y)=\mathfrak g_K(y+e),\qquad
 X(y)=\frac{y+e}{w(y)}.
\end{equation}
The function $w$ is convex and
\begin{equation}\label{reg:gauge-bounds}
 \frac{\sqrt{1+|y|^2}}{R}\leq w(y)\leq\sqrt{1+|y|^2}.
\end{equation}
The map $X$ parametrizes $\{x\in\partial K:x\cdot e>0\}$ and is
bi-Lipschitz on bounded $y$-sets. Its Aleksandrov's measure is
\[
 \operatorname{MA}_w(A)=|\partial w(A)|,
\]
where $\partial w$ is the convex subdifferential and $|\cdot|$
denotes $(n-1)$-dimensional Lebesgue measure.

We next transfer the weighted estimates to sections of a convex function in projective coordinates.
\begin{proposition}\label{reg:weak-ma}
Assume that  \eqref{reg:prescription} and \eqref{reg:normalization} hold and that  $0<f_-\leq f\leq f_+<\infty$  almost everywhere on $\Sphere$. Then, for every
bounded Borel set $A\subset e^\perp$,  we have
\begin{equation}\label{reg:weak-ma-eq}
 \operatorname{MA}_w(A)
 =\gamma_{n,s}\int_{X(A)}\frac{x\cdot e}{h_K(\nu_K(x))^n f(\nu_K(x))}
                        q_K(x)^2\,d\HH^{n-1}(x).
\end{equation}
For each fixed $0<M<\infty$,  on $\{|y|<M\}$ we have
\begin{equation}\label{reg:ma-comparison}
 c\,q_K(X(y))^2\,dy\leq d\operatorname{MA}_w(y)
                 \leq C\,q_K(X(y))^2\,dy,
\end{equation}
where $c,C>0$ depend on $n,R,M,f_-,f_+$.
\end{proposition}

\begin{proof}
Let $G\subset\Sphere$ be the set of directions $\nu$ for which
$K$ has a unique boundary point $x_\nu$.  $\nu\mapsto x_\nu$ is continuous on $G$.
By \eqref{reg:prescription},
\begin{equation}\label{reg:gauss-transfer}
 \gamma_{n,s}(\nu_K)_*(q_K^2\,d\mathcal{H}^{n-1})
 =f\,d\sigma.
\end{equation}
Thus $x_{\nu_K(x)}=x$ for $q_K^2\,d\mathcal{H}^{n-1}$-almost every $x$.

Set $z(\nu)=\nu/h_K(\nu)$ and
$\mathcal T(\nu)=\operatorname{proj}_{e^\perp}z(\nu)$.
Since $w(y)=h_{K^\circ}(y+e)$, where $K^\circ$ is the polar body of $K$, projecting the exposed face
of $K^\circ$ in direction $y+e$ onto $e^\perp$ gives
\begin{equation}\label{reg:slopes}
 \partial w(y)=\{\mathcal T(\nu):\nu\in\Sphere,\ 
                         X(y)\cdot\nu=h_K(\nu)\}.
\end{equation}
For a bounded Borel set $A\subset e^\perp$, put
$G_A=\{\nu\in G:x_\nu\in X(A)\}$. By \eqref{reg:slopes},
\[
 \mathcal T(G_A)\subset\partial w(A)
 \subset\mathcal T(G_A)\cup\mathcal T(\Sphere\setminus G).
\]
Since
$\mathcal T$ is Lipschitz, the set $\mathcal T(\Sphere\setminus G)$ is null. 

For $\nu\in G_A$, we have $x_\nu\cdot e>0$ and
$z(\nu)\cdot x_\nu=1$. Thus $z(\nu)$ is the upper endpoint
of its fiber in $K^\circ$ parallel to $e$, so $\mathcal T$ is
injective on $G_A$. Differentiating $z$ and projecting its
area vector onto $e$ gives, for $\nu\in G_A$,
\begin{equation}\label{reg:polar-jacobian}
 J_{n-1}\mathcal T(\nu)
 =\frac{(h_K(\nu)\nu+\nabla_{\Sphere}h_K(\nu))\cdot e}
        {h_K(\nu)^n}
 =\frac{x_\nu\cdot e}{h_K(\nu)^n}.
\end{equation}
Combining this with \eqref{reg:gauss-transfer}  yields
\begin{align*}
 \operatorname{MA}_w(A)
 &=|\mathcal T(G_A)|\\
 &=\int_{G_A}\frac{x_\nu\cdot e}{h_K(\nu)^n f(\nu)}
                 f(\nu)\,d\HH^{n-1}(\nu)\\
 &=\gamma_{n,s}\int_{X(A)}
   \frac{x\cdot e}{h_K(\nu_K(x))^n f(\nu_K(x))}
   q_K(x)^2\,d\mathcal{H}^{n-1}(x).
\end{align*}
Finally, on $|y|<M$, the map $X$ is bi-Lipschitz and
$(1+M^2)^{-1/2}\le X(y)\cdot e=1/w(y)\le R$.
Applying \eqref{reg:weak-ma-eq} to $X$, using $1\le h_K\le R$
and $f_-\le f\le f_+$ gives \eqref{reg:ma-comparison}.
\end{proof}

\begin{lemma}\label{reg:sections}
Let $S=\{y:w(y)<\ell(y)\}$ be a nonempty bounded section,
where $\ell$ is affine. If $S\subset B_M(0)\subset e^\perp$, then
\begin{equation}\label{reg:weighted-sections}
 \int_S\delta_S(y)^s\,d\operatorname{MA}_w(y)
       \leq C\operatorname{MA}_w(\tfrac12 S).
\end{equation}
Here $\tfrac12 S$ is the contraction of $S$ by $1/2$ about its
centroid, and $C$ is independent of the particular section.
\end{lemma}
\begin{proof}
Write \(\ell(y)=a\cdot y+b_0\), with \(a\in e^\perp\), and set
\[
v=a+b_0e,\qquad F=\{x\in\partial K:v\cdot x>1\}.
\]
Since \(X(y)=(y+e)/w(y)\), we have
\[
v\cdot X(y)=\frac{\ell(y)}{w(y)}.
\]
Thus \(y\in S\) if and only if \(X(y)\in F\). As \(X\) parametrizes
\(\partial K\cap\{x\cdot e>0\}\), it follows that
\[
X(S)=F\cap\{x\cdot e>0\}.
\]

Suppose that some \(x_1\in F\) satisfies \(x_1\cdot e\leq 0\).
Choose \(y_0\in S\) and set \(x_0=X(y_0)\). Since \(x_0\cdot e>0\),
the segment \([x_0,x_1]\) meets \(e^\perp\) at a point \(z\).
By convexity of \(K\), we have \(z\in K\), so \(\mathfrak g_K(z)\leq 1\).
Moreover, both endpoints satisfy \(v\cdot x_i>1\), and hence
\(v\cdot z>1\). Since \(z\cdot e=0\), this gives
\[
a\cdot z=v\cdot z>1.
\]

We now show that the entire ray \(\{y_0+tz:t\geq 0\}\) lies in \(S\).
By the definition of \(\mathfrak g_K\),
\[
\begin{aligned}
w(y_0+tz)
&=\mathfrak g_K(y_0+e+tz) \\
&\leq w(y_0)+t\,\mathfrak g_K(z) \\
&\leq w(y_0)+t
 < \ell(y_0)+t\,a\cdot z
 = \ell(y_0+tz).
\end{aligned}
\]
Then \(y_0+tz\in S\) for every \(t\geq 0\). Since \(a\cdot z>1\),
we have \(z\neq 0\), contradicting the boundedness of \(S\).
Thus \(F\subset\{x\cdot e>0\}\), and therefore \(F=X(S)\).

Let $E=\Int_{\{v\cdot x=1\}}(K\cap\{v\cdot x=1\})$.
The projective map from $S$ onto $E$ is
\begin{equation}\label{reg:section-projective}
 \mathcal P(y)=\frac{y+e}{\ell(y)}.
\end{equation}
The radial map from $F$ to $E$ is $x\mapsto x/(v\cdot x)$,
so these two projections agree under $X$.
On $\overline S$,
\begin{equation}\label{reg:ell-bounds}
 R^{-1}\leq\ell(y)\leq\sqrt{1+M^2}.
\end{equation}
Indeed, $\ell\geq w\geq R^{-1}$ and
$\sup_{\overline S}\ell=\sup_{\partial S}w\leq\sqrt{1+M^2}$.
For a chord $[y^-,y^+]$ and $y$ in its interior,
\eqref{reg:section-projective} gives
\begin{equation}\label{reg:chord-ratio}
 \frac{|\mathcal P(y)-\mathcal P(y^-)|}
      {|\mathcal P(y)-\mathcal P(y^+)|}
 =\frac{|y-y^-|}{|y-y^+|}\frac{\ell(y^+)}{\ell(y^-)}.
\end{equation}
Taking the infimum over chords and using that $\mathcal P$ maps
$S$ onto $E$ gives
\begin{equation}\label{reg:delta-transfer}
 \delta_S(y)\asymp\delta_E(\mathcal P(y)).
\end{equation}
The cutting plane is at distance $1/|v|$ from the origin. The two
cases $1/|v|\geq1/2$ and $1/|v|<1/2$ are covered by
\eqref{reg:C-eq} and \eqref{reg:large-cap}, respectively; in both,
\[
 F=X(S),\qquad \HH^{n-1}(F)\asymp |S|,
\]
\[
 \int_S\delta_S^s\,d\operatorname{MA}_w
       \leq C |S|\essinf_F q_K^2.
\]
By \eqref{reg:ma-comparison},
\[
 \operatorname{MA}_w(\tfrac12 S)
       \geq c|\tfrac12 S|\essinf_F q_K^2
       =c2^{-(n-1)}|S|\essinf_F q_K^2.
\]
Combining the two inequalities proves \eqref{reg:weighted-sections}.
\end{proof}

We next apply Jerison's theorem. For convex $v$ on $D\subset\R^{n-1}$, let $D_\varepsilon(C)$ denote
the section condition
\begin{equation}\label{reg:D-eps}
 \int_S\delta_S^{1-\varepsilon}\,d\operatorname{MA}_v
       \leq C\operatorname{MA}_v(\tfrac12 S)
\end{equation}
for every section $S\Subset D$, with $\tfrac12 S$ centered at its
centroid. The condition is invariant under affine changes of $y$ and
positive rescalings of $v$.

\begin{theorem}\label{reg:weighted-c1}
Let $E\subset\R^{n-1}$ be a bounded open convex set and let
$\phi\in C(\overline E)$ be convex and vanish on $\partial E$.
Suppose that there exist $0<\varepsilon<1$ and $C>0$ such that,
for every affine function $L\leq0$ on $E$, the section
$F=\{x\in E:\phi(x)<L(x)\}$, whenever nonempty, satisfies
\begin{equation}\label{reg:D-eps-theorem}
 \int_F\delta_F^{1-\varepsilon}\,d\operatorname{MA}_\phi
       \leq C\operatorname{MA}_\phi(\tfrac12 F),
\end{equation}
where $\tfrac12 F$ denotes the contraction of $F$ by a factor
of $1/2$ about its centroid. Let $\ell$ be an affine function satisfying
$\ell\leq\phi$ on $\overline E$. If the contact set
\[
 \{x\in\overline E:\phi(x)=\ell(x)\}
\]
contains two distinct points of $E$, then it meets $\partial E$. If, in addition, $\phi$ is strictly convex in $E$, then
$\phi\in C^{1,\beta}_{\rm loc}(E)$ for some
$\beta=\beta(n-1,\varepsilon,C)>0$.
\end{theorem}

\begin{proof}
This follows from the supporting-plane case of
\cite[Theorem~7.1]{Jerison1996}.
\end{proof}

\begin{proposition}\label{reg:strict-c1}
Every $K$ satisfying the assumptions of
Theorem~\ref{thm:intro-regularity} is strictly convex and has
$C^{1,\beta}$ boundary for some $\beta>0$.
\end{proposition}

\begin{proof}
Fix $e\in\Sphere$ and consider the gauge chart $w$ defined
in \eqref{reg:gauge-chart}. Set $D_0=\{w<2\}$ and $u=w-2$.
By \eqref{reg:gauge-bounds}, we have
\[
 D_0\subset B_{2R},\qquad
 u\in C(\overline{D_0}),\quad
 u|_{\partial D_0}=0,\quad u<0\text{ in }D_0.
\]
Let $L$ be an affine function satisfying $L\leq0$ on $D_0$,
and suppose that
\[
 F=\{y\in D_0:u(y)<L(y)\}
\]
is nonempty. Since $w-L$ is convex and $w-L\geq2$
on $\partial D_0$, the convex set $\{w-L<2\}$ cannot
meet both $D_0$ and its complement. Then
\[
 F=\{y:w(y)<2+L(y)\}
\]
is a bounded section of $w$ contained in $B_{2R}$.
Since $\operatorname{MA}_u=\operatorname{MA}_w$,
combining Lemma~\ref{reg:sections} with $M=2R$, we have
\[
 \int_F\delta_F^s\,d\operatorname{MA}_u
 \leq C\operatorname{MA}_u(\tfrac12 F).
\]
Thus the assumptions of Theorem~\ref{reg:weighted-c1}
are satisfied with $\varepsilon=1-s$.

Suppose that $K$ has a nontrivial supporting face in
direction $e_0$. Taking $e=e_0$ in the gauge chart, we have
\[
 \min_{e_0^\perp}w=\frac1{h_K(e_0)},\qquad
 \left\{w=\frac1{h_K(e_0)}\right\}
 =
 \left\{\frac{x}{h_K(e_0)}-e_0:
 x\in K,\ x\cdot e_0=h_K(e_0)\right\}.
\]
Since $h_K(e_0)\geq1$, the constant affine function
\[
 \ell\equiv h_K(e_0)^{-1}-2=\min_{D_0}u<0
\]
supports $u$ along a nontrivial segment in $D_0$.
However, since $u=0$ on $\partial D_0$, by Theorem \ref{reg:weighted-c1}, this is a contradiction. Thus  $K$ is strictly convex.

For arbitrary $e\in\Sphere$, the strict convexity of $K$
implies that of $w$. Indeed, equality in the convexity
inequality for two distinct points $y_0,y_1$ would yield
a nontrivial segment in $\partial K$ joining
$X(y_0)$ and $X(y_1)$.
Therefore, Theorem~\ref{reg:weighted-c1} gives
$u\in C^{1,\beta}_{\rm loc}(D_0)$ for some $\beta>0$.

Due to
\[
 X(y)=\frac{y+e}{w(y)},\qquad
 D\bigl(\operatorname{proj}_{e^\perp}X\bigr)(0)
 =w(0)^{-1}I,
\]
the inverse function theorem yields a $C^{1,\beta}$
graph representation of $\partial K$ near $X(0)$.
A finite covering of $\partial K$ completes the proof.
\end{proof}


To prove Theorem~\ref{thm:intro-regularity}, we need the following lemma.
\begin{lemma}\label{reg:q-holder}
If $\partial K\in C^{1,\beta}$, we obtain
\begin{equation}\label{reg:q-holder-eq}
 q_K\in C^\eta(\partial K),\qquad
                  0<\eta<\min\{\beta,s\}.
\end{equation}
\end{lemma}
\begin{proof}
Choose $L>R+1$ and set $D=B_L(0)\setminus K$, then we have
\[
 (-\Delta)^sv_K=0\text{ in }D,\qquad v_K=0\text{ on }K,
 \qquad 0\leq v_K\leq1\text{ in }\R^n.
\]
For $0<\eta<\min\{\beta,s\}$, \cite[Theorem~1.2]{RS2017reg} gives
\[
 \frac{v_K}{d^s}\in C^\eta\quad\text{up to }\partial K,
 \qquad d=\dist(\cdot,\partial D).
\]
For $x\in\partial K$ and small $t>0$, there is
\[
 d(x+t\nu_K(x))=\dist(x+t\nu_K(x),K)=t,
 \qquad \frac{v_K(x+t\nu_K(x))}{d(x+t\nu_K(x))^s}
       =\frac{v_K(x+t\nu_K(x))}{t^s}\longrightarrow q_K(x).
\]
Thus \eqref{reg:q-holder-eq} follows.
\end{proof}

Using the above results, we now prove Theorem~\ref{thm:intro-regularity}.

\begin{proof}[Proof of Theorem~\ref{thm:intro-regularity}]
Proposition~\ref{reg:strict-c1} gives $C^{1,\beta}$. Let
$f\in C^{\alpha}(\Sphere)$ and write a boundary chart as
$x(y)=(y,\varphi(y))$, with $\varphi$ convex and
$p=D\varphi(y)$. Then
\[
\nu(p)=\frac{(p,-1)}{\sqrt{1+|p|^2}},\qquad
 d\HH^{n-1}=\sqrt{1+|p|^2}\,dy,\qquad
 d\sigma=(1+|p|^2)^{-n/2}\,dp.
\]
Applying \eqref{reg:gauss-transfer} in these coordinates gives
\begin{equation}\label{reg:graph-ma}
 d\operatorname{MA}_\varphi(y)
  =\gamma_{n,s}(1+|D\varphi(y)|^2)^{(n+1)/2}
      \frac{q_K(x(y))^2}
           {f(\nu(D\varphi(y)))}\,dy.
\end{equation}
The equality holds in the sense of Aleksandrov.
Indeed, by Proposition~\ref{reg:strict-c1}, $K$ is strictly
convex and $\partial K$ is of class $C^{1,\beta}$.
Thus the Gauss map is a homeomorphism between $\partial K$
and $\Sphere$. Since $p\mapsto\nu(p)$ is bi-Lipschitz on
bounded sets, the identity follows from
\eqref{reg:gauss-transfer} and the above change of variables. By Lemma~\ref{reg:q-holder}, $q_K\in C^\eta$ for some $\eta>0$;
also $q_K\geq c>0$ by \eqref{reg:global-trace}. Since  
$D\varphi\in C^\beta$, for every $0<\gamma<\min\{\eta,\alpha\beta\}$, we have
\[
 f\circ\nu\circ D\varphi\in C^{\alpha\beta},\qquad
 g(y):=\gamma_{n,s}(1+|D\varphi|^2)^{(n+1)/2}
 \frac{q_K(x(y))^2}
{f(\nu(D\varphi(y)))}\geq c>0,
 \qquad g\in C^\gamma.
\]
Now applying \cite{Caffarelli1989reg,Caffarelli1990reg,Caffarelli1991reg}, we conclude that 
$\varphi\in C^{2,\gamma}$. A finite cover gives $\partial K\in C^{2,\gamma}$. 

Assume now that $f\in C^{k,\alpha}(\Sphere)$ for an integer $k\geq0$.
Fix $0<\delta<\min\{\gamma,\alpha,s,1-s\}$. Since $\varphi\in C^{2,\gamma}$,
\eqref{reg:graph-ma} gives $\det D^2\varphi=g>0$ pointwise. By convexity,
$D^2\varphi$ is positive definite. The linearized equation is therefore
uniformly elliptic on compact subsets of each chart. Let $m\geq1$ be an integer and suppose that $\partial K\in C^{m+1,\delta}$.
Take $D=B_L(0)\setminus K$ as in Lemma~\ref{reg:q-holder}. By
\eqref{reg:VK-properties}, $v_K$ is bounded on $\R^n$, is $s$-harmonic
in $D$, and vanishes on $K$. Applying \cite[Theorem~1.4]{AR2020reg}
locally at $\partial K$ with exponent $m+\delta$ gives
$W:=v_K/d_*^s\in C^{m,\delta}$ up to $\partial K$, where $d_*$ is a
$C^{m+1,\delta}$ regularized distance to $\partial D$. Our choice of
$\delta$ ensures that $m+\delta$ and $m+\delta\pm s$ are not integers.
For $x\in\partial K$, the distance from $x+t\nu_K(x)$ to $\partial D$
equals $t$ for small $t>0$. Since $d_*$ is comparable to this distance,
$d_*(x+t\nu_K(x))/t\to\partial_{\nu_K}d_*(x)>0$ as $t\downarrow0$.
The definition of the normal trace now gives
\[
 q_K(x)=W(x)\bigl(\partial_{\nu_K}d_*(x)\bigr)^s .
\]
Both factors are $C^{m,\delta}$ on $\partial K$, so
$q_K\in C^{m,\delta}(\partial K)$. For $1\leq m\leq k$, if $\partial K\in C^{m+1,\delta}$, then
$q_K\circ x$, $D\varphi$, and $\nu\circ D\varphi$ are all $C^{m,\delta}$
in the graph coordinates above. Since $f\in C^{k,\alpha}$ and
$f\geq f_->0$, the density $g$ in \eqref{reg:graph-ma} is $C^{m,\delta}$.
Interior Schauder estimates for the linearized equation, using difference
quotients for the first differentiation, give $\varphi\in C^{m+2,\delta}$
on smaller charts. Starting from $\partial K\in C^{2,\gamma}$ and
covering $\partial K$ at each step yields $\partial K\in C^{k+2,\delta}$.
For $k=0$ this already follows from the initial estimate. Apply the trace estimate once more with $m=k+1$. Then $q_K\circ x$,
$D\varphi$, and $\nu\circ D\varphi$ are $C^{k+1,\delta}$, so their
derivatives of order $k$ are locally Lipschitz. It follows that
$g\in C^{k,\alpha}$. For $k=0$, the interior $C^{2,\alpha}$ estimate
used above gives $\varphi\in C^{2,\alpha}$. For $k\geq1$, differentiate
$\det D^2\varphi=g$ a total of $k$ times. The cofactor matrix of
$D^2\varphi$ is locally Lipschitz, as are the lower-order terms, which
involve derivatives of $\varphi$ of order at most $k+1$. Since
$D^k g\in C^\alpha$, the interior Schauder estimate gives
$\varphi\in C^{k+2,\alpha}$ on smaller charts. A finite cover yields
$\partial K\in C^{k+2,\alpha}$.
\end{proof}

\section*{Declaration of generative AI and AI-assisted
technologies in the manuscript preparation process} During the preparation of this work, the authors used ChatGPT
(OpenAI) to assist with drafting and revising the
manuscript. After using this tool, the authors carefully
reviewed and edited the content as needed and take full
responsibility for the content of the published article.

\end{document}